\documentclass[11pt,a4paper]{amsart}

\usepackage[T1]{fontenc}
\usepackage[margin=1in]{geometry}
\usepackage{amsmath,amssymb,amsthm,mathtools}
\usepackage{booktabs}
\usepackage{graphicx}
\usepackage{tikz}
\usepackage{enumitem}
\usepackage{hyperref}

\hypersetup{
  pdftitle={Lapidary numbers, a Gaussian limit shape, and optimal search for hysteresis thresholds},
  pdfauthor={Chao Chen},
  pdfsubject={Preprint, Version 2.0},
  colorlinks=true,
  linkcolor=blue,
  citecolor=blue,
  urlcolor=blue
}

\newtheorem{theorem}{Theorem}[section]
\newtheorem{proposition}[theorem]{Proposition}
\newtheorem{lemma}[theorem]{Lemma}
\newtheorem{corollary}[theorem]{Corollary}
\theoremstyle{definition}

\newtheorem{remark}[theorem]{Remark}

\newcommand{\R}{\mathbb{R}}
\newcommand{\Z}{\mathbb{Z}}

\newcommand{\E}{\mathbb{E}}
\newcommand{\cT}{\mathcal{T}}
\newcommand{\cA}{\mathcal{A}}
\newcommand{\cS}{\mathcal{S}}
\newcommand{\one}{\mathbf{1}}
\newcommand{\Fib}{\mathrm{Fib}}
\DeclareMathOperator{\sgn}{sgn}
\DeclareMathOperator{\Area}{Area}
\DeclareMathOperator{\Unif}{Unif}
\DeclareMathOperator{\Exp}{Exp}
\DeclareMathOperator{\Lip}{Lip}

\title[Lapidary numbers and hysteresis search]{Lapidary numbers, a Gaussian limit shape, and optimal search for hysteresis thresholds}

\author{Chao Chen}
\address{FastReal (Hangzhou Heart of the Abyss Technology Co., Ltd.), Hangzhou, China}
\email{chenchao@fastreal.cn}
\thanks{The author holds a bachelor's degree from Shandong University.}
\date{December 31, 2026}
\dedicatory{Version 2.0}


\begin{document}

\begin{abstract}
Starting at $(1)$, repeatedly take the multiset union of a partition and its conjugate. The Durfee side $L(k)$ of the $k$th partition equals the largest common alphabet size in the game of throwing $k$ stones. We prove that $L(k)\sim (2\pi(\ln 2)^2)^{-1/4}2^{k/2}k^{-1/4}$ and give explicit bounds for all $k\ge 2$. The diffusively rescaled polar-log density converges uniformly to the centered Gaussian density of variance $(\ln 2)^2/4$. An entropy estimate and a staircase change of variables eliminate lattice oscillations. For a binary relay we give an exact recurrence for arbitrary interleavings of the two threshold sets. If there are at most $n$ candidates per threshold and the number of feasible pairs satisfies $A_n\sim\rho n^2$ with $\rho>0$, the optimal worst-case query count is $\lceil B(n)+\log_2\rho+o(1)\rceil$, where $B(n)=2\log_2 n+\frac{1}{2}\log_2\log_2 n+\frac{1}{2}\log_2(\pi(\ln 2)^2)$. A common grid gives the shift $-1$ before rounding. For separated sets of size $2^r$, the excess over $2r$ first reaches four at $r=34$. Finally, the number $D(k)$ of distinct parts (OEIS A064660) satisfies $D(k)\le 2L(k)$ and $D(k)/k^m\to\infty$ for every fixed $m>0$. We count jumps near successive Fibonacci levels.
\end{abstract}

\maketitle

\section{Introduction and Main Results}\label{sec:intro}

In 2002, Naohiro Nomoto introduced the partition sequence $\lambda^{(1)}=(1)$,
\begin{equation}\label{eq:nomoto}
  \lambda^{(k+1)} = \lambda^{(k)} + (\lambda^{(k)})^* \qquad (k \ge 1),
\end{equation}
where $\lambda+\mu$ denotes multiset union of parts (adding part multiplicities) and $\lambda^*$ denotes the conjugate partition~\cite{OEIS-A064660}. By induction, $|\lambda^{(k)}|=2^{k-1}$, its largest part is the Fibonacci number $\Fib_k$, and its number of parts is $\Fib_{k+1}$ (with $\Fib_1=\Fib_2=1$). Nomoto recorded the number of distinct parts $D(k)$ of $\lambda^{(k)}$ as OEIS~A064660 (indexed from $k=1$).

In the stone-throwing problem, two players take turns removing one or more stones from a common pile of $k$ stones. Both observe the number removed on each turn. Each player has a private message and must recover the other player's message when the pile is empty. Let $L(k)$ be the largest common alphabet size for which every message pair can be exchanged without error. Problem~15 in~\cite{Kvant2012} asks whether $L(26)\ge1700$. See also~\cite{dxdy2013,PuzzlingSE625,MathSE836645}.

Taylor~\cite{Taylor2014,Taylor2018} called these quantities the \emph{lapidary numbers} and identified $L(k)$ with the Durfee side length of $\lambda^{(k)}$ for $k\ge1$. The entry A332755~\cite{OEIS-A332755} also includes the value $1$ at index $0$. Taylor obtained the bounds
\begin{equation}\label{eq:taylor_bounds}
  c_0\,\frac{2^{k/2}}{\sqrt{k}} \;\le\; L(k) \;\le\; 2^{(k-1)/2}
\end{equation}
for an absolute constant $c_0>0$. The upper bound follows from the area of the diagram. For the lower bound, Taylor credited Zeng~\cite{PuzzlingSE625} with a strategy that fixes each player's allotment of stones and number of turns. We close the gap in~\eqref{eq:taylor_bounds} by determining the power of $k$ and the leading constant for $L(k)$.

The same recurrence governs a search problem for a binary relay. Starting in the low state, the relay switches to high at or above the rising threshold $U$ and back to low at or below the falling threshold $D$. A query sets a voltage and observes the resulting state. Every query costs one step, even if the outcome is forced. No final reset is required.

Without hysteresis memory, two independent binary searches locate $U$ and $D$ in at most $2\lceil\log_2 n\rceil$ queries. Hysteresis couples the two searches: querying $U$ from the low state can flip the relay to high, forcing the next query onto $D$ unless a step is spent resetting the state. Each stay preserves the active threshold axis, whereas each flip transposes the roles of $U$ and $D$. Let $T(n)$ be the minimum worst-case number of queries when each threshold has $n$ candidates and every rising candidate exceeds every falling candidate. Let $T_\triangle(n)$ denote the corresponding cost on the common grid $1\le D<U\le n$, and put $N_t^\triangle=\max\{n\ge2:T_\triangle(n)\le t\}$.

\subsection{Main results}

Throughout the paper, set
\[
  a := \tfrac{1}{2}\ln 2, \qquad C_* := \frac{1}{a\sqrt{2\pi}}, \qquad G_*(z) := C_* e^{-z^2/(2a^2)},
\]
and define the asymptotic threshold baseline
\[
  B(n) := 2\log_2 n + \tfrac{1}{2}\log_2\log_2 n + \tfrac{1}{2}\log_2\bigl(\pi(\ln 2)^2\bigr).
\]
In Section~\ref{sec:polar}, each partition $\lambda^{(t+1)}$ is normalized to a unit-area planar hypograph $\phi_t$ whose polar-log boundary defines a probability density $f_t$ on $\R$ satisfying the exact Durfee identity $d_t:=L(t+1)=2^{t/2}\sqrt{f_t(a)}$.

\begin{theorem}[Global Gaussian Local Limit Theorem and Sharp Leading Constant]\label{thm:exact}
As $t\to\infty$, the rescaled polar-log density converges uniformly on $\R$ to $G_*$:
\begin{equation}\label{eq:unif_clt}
  \lim_{t\to\infty}\sup_{z\in\R}\left|\sqrt{t}\,f_t(\sqrt{t}\,z) - G_*(z)\right| = 0.
\end{equation}
Consequently, as $t,k\to\infty$,
\begin{equation}\label{eq:exact_const}
\begin{aligned}
  \frac{d_t}{2^{t/2} t^{-1/4}} &\longrightarrow \sqrt{C_*} = \left(\frac{2}{\pi(\ln 2)^2}\right)^{1/4} \approx 1.07289519, \\
  \frac{L(k)}{2^{k/2} k^{-1/4}} &\longrightarrow \left(\frac{1}{2\pi(\ln 2)^2}\right)^{1/4} \approx 0.75865147.
\end{aligned}
\end{equation}
For the disjoint hysteresis switch, the integer complexity $T(n)$ satisfies
\begin{equation}\label{eq:Tn_exact}
  \liminf_{n\to\infty}\bigl(T(n) - B(n)\bigr) = 0, \qquad
  \limsup_{n\to\infty}\bigl(T(n) - B(n)\bigr) = 1.
\end{equation}
There is a sequence $\epsilon_n\to0$ such that $T(n)=\lceil B(n)+\epsilon_n\rceil$. If $\Theta_t$ has density $f_t$, then every positive absolute moment of $\Theta_t/\sqrt t$ converges to the corresponding moment of $\mathcal N(0,a^2)$. Moreover, $h(\Theta_t)=\tfrac12\ln(2\pi e a^2t)+o(1)$.
\end{theorem}

Our second theorem gives explicit elementary bounds valid for every finite $t\ge 1$ and $n\ge 2$ without invoking Theorem~\ref{thm:exact}.

\begin{theorem}[Computer-Free All-$t$ Explicit Bounds]\label{thm:explicit}
For every integer $t\ge 1$ and every integer $n\ge 2$ (writing $l:=\log_2 n$),
\begin{equation}\label{eq:explicit_dt}
  \frac{1}{32}\,2^{t/2} t^{-1/4} \;\le\; d_t \;\le\; 4\,2^{t/2} t^{-1/4},
\end{equation}
and
\begin{equation}\label{eq:explicit_Tn}
  -\frac{7}{2} \;\le\; T(n) - 2l - \tfrac{1}{2}\log_2 l \;<\; 13.
\end{equation}
\end{theorem}

For arbitrary finite candidate sets $U,D$, let $T(U,D)$ denote the optimal worst-case cost from \textsc{low} with all pairs $(u,d)$ satisfying $d<u$ admitted. Write $A(U,D)$ for the number of such pairs. This area determines the centering term under a size condition, although it need not determine the exact cost at a fixed size.

\begin{theorem}[Interleaved Thresholds and the Area Law]\label{thm:triangle}
The oriented Ferrers diagram of the feasible pairs gives the exact recurrence~\eqref{eq:ferrers_dp}. Identifying $u-d$ alone costs as much as identifying the pair. Suppose $|U_n|,|D_n|\le n$ and $A_n:=A(U_n,D_n)\sim\rho n^2$ for some $\rho>0$. Then
\begin{equation}\label{eq:area_law}
 T(U_n,D_n)=\left\lceil B(n)+\log_2\rho+o(1)\right\rceil .
\end{equation}
More generally, if $A_n\to\infty$ and the two projections of the feasible set have sizes $O(\sqrt{A_n})$, the cost is $\lceil B(\sqrt{A_n})+o(1)\rceil$.

On the common grid $1\le D<U\le n$, the three-parameter recurrence of Proposition~\ref{prop:tri_rec} gives $T(\lfloor n/2\rfloor)\le T_\triangle(n)\le T(n-1)$ for $n\ge2$. In this case $\rho=1/2$, so $T_\triangle(n)=\lceil B(n)-1+o(1)\rceil$. In addition,
\begin{equation}\label{eq:tri_exact}
\begin{aligned}
 N_t^\triangle/d_t &\longrightarrow \sqrt{2},\\
 \liminf_{n\to\infty}\bigl(T_\triangle(n)-B(n)+1\bigr)&=0,\qquad
 \limsup_{n\to\infty}\bigl(T_\triangle(n)-B(n)+1\bigr)=1.
\end{aligned}
\end{equation}
\end{theorem}

A different feature of the same diagrams is the number of corners. Its growth depends on the integer recurrence even after the limiting shape is known.

\begin{theorem}[Bounds and Overlap Structure for OEIS~A064660]\label{thm:a064660}
Let $\varphi:=(1+\sqrt{5})/2$ and let $D(k)$ be the number of distinct parts of $\lambda^{(k)}$. For every $k\ge1$ we have $D(k)\le 2L(k)$. For each fixed real $m>0$,
\[
 \lim_{k\to\infty}D(k)/k^m=\infty .
\]
Theorem~\ref{thm:jump_count} quantifies this growth. We also prove the elementary quadratic bound below. The upper bound follows from Theorem~\ref{thm:exact}.
\begin{equation}\label{eq:a064660_bounds}
\begin{aligned}
 \liminf_{k\to\infty}\frac{D(k)}{k^2}
 &\ge \frac{1}{2\sqrt{5}\,\varphi}\approx 0.1381966,\\
 \limsup_{k\to\infty}\frac{D(k)}{2^{k/2}k^{-1/4}}
 &\le \left(\frac{8}{\pi(\ln 2)^2}\right)^{1/4}\approx 1.5173029.
\end{aligned}
\end{equation}
Furthermore, letting $C_t$ be the number of integers appearing simultaneously as a part size of $\lambda^{(t+1)}$ and as a part size of $(\lambda^{(t+1)})^*$, we have $D(t+1)=\sum_{j=0}^\infty 2^{-j-1}C_{t+j}$, and $D(t+1)/d_t\to\alpha$ holds if and only if $C_t/d_t\to(2-\sqrt{2})\alpha$.
\end{theorem}

Finally, we determine the first bit-width at which the overhead $T(2^r)-2r$ exceeds three.

\begin{proposition}[Certified Turning Point for $r$-Bit Threshold Resolution]\label{prop:r34}
The worst-case overhead $T(2^r)-2r$ equals $+1$ for $r=1$, $+2$ for $r\in\{2,3,4\}$, $+3$ identically for all $5\le r\le 33$, and first reaches $+4$ at $r=34$ (where $T(2^{34})=72$).
\end{proposition}

\subsection{Key ideas and departure from prior methods}

Previous bounds on $L(k)$~\cite{PuzzlingSE625,Taylor2014,Taylor2018} relied entirely on discrete combinatorial counting. The upper bound $2^{(k-1)/2}$ used only the total partition size $|\lambda^{(k)}|=2^{k-1}$, while the lower bound $c_0 2^{k/2}k^{-1/2}$ fixed each player's turn count and stone budget in advance, discarding adaptive switching and leaving a $\sqrt{k}$ gap. Our analysis departs from that discrete approach in three ways.

First, we unify the hysteresis search problem and the stone game under a continuous, area-preserving operator $\cT$ on normalized diagrams $\phi_t$, and pass to polar-log coordinates $(u,r)=(\frac12\ln(x/y),\frac12\ln(xy))$. In these coordinates, diagram area becomes a probability density $f_t$, the Durfee side length becomes the single-point value $d_t=2^{t/2}\sqrt{f_t(a)}$, and the recursion acts macroscopically as symmetric diffusion with step size $a=\frac12\ln 2$.

Second, constructing smooth, symmetric inner and outer Legendre-type barrier envelopes $h_t^\pm$ preserved by the monotone, $1$-homogeneous operator $\cT$ confines $f_t$ within two-sided Gaussian tails. This closes the $\sqrt{k}$ exponent gap to $d_t=\Theta(2^{t/2}t^{-1/4})$ and also supplies the computer-free finite bounds of Theorem~\ref{thm:explicit}.

Third, a weak central limit theorem alone does not determine the pointwise value $f_t(a)$, and linear averaging fails outright. Under the linear operator $\cA^{t-1}\phi_1$ (the discrete heat equation in log-abscissa coordinates), $2a$-periodic lattice phases from the initial step never decay, so the normalized Durfee radius oscillates permanently across $[(2/\pi)^{1/4},(8/\pi)^{1/4}]$ (Remark~\ref{rem:obstruction} and Figure~\ref{fig:constant_convergence}). The decisive mechanism in the true recursion is the nonlinear transpose $\phi_t^\top$: it gives a nonnegative entropy increment $\delta_t=h_{t+1}-h_t\ge 0$, produces a summable Fisher-type residual $\sum D_t^\circ<\infty$ that forces near-symmetry along dense good times, and provides an exact staircase change of variables that eliminates all $2a$-periodic phase dependence. Shifting the barriers in time then propagates uniform Gaussian convergence from good times to every large $t$.

Two further arguments use the discrete staircase. For interleaved thresholds, the state records which axis the next query can cut. To bound the area of a solvable diagram, we charge each incomplete row or column at a fixed tree depth to its last feasible cell. In the opposite direction we enclose the diagram by a decreasing polygonal curve. Bisecting area with a small additional weight on that curve controls the enclosing rectangle of every leaf. The two estimates give~\eqref{eq:area_law}.

For distinct parts, a jump of the conjugate partition produces a later jump at an explicitly computable position. At each fixed Fibonacci level we bound the displacement from both sides by estimating the deficit below that level. The displacement exceeds the width of the interval in which new jumps enter. We can therefore count jumps introduced at different times without counting any final position twice.

\subsection{Outline of the proofs}

Section~\ref{sec:model} relates search on a disjoint grid to the stone game. Section~\ref{sec:polar} converts the partition recurrence into an area-preserving map on diagrams. In polar-log coordinates the area becomes a probability measure, and its density at a single point determines the Durfee side length.

The main difficulty is that a weak central limit theorem does not control this density at a point. Section~\ref{sec:barriers} gives uniform tail bounds. In Section~\ref{sec:exact_proof}, Lemma~\ref{lem:lip_est} permits a comparison with a random walk that gives weak convergence. An entropy estimate then selects times at which the rescaled densities are compact in position and lattice phase. In Lemma~\ref{lem:kill_phase}, a change of variables along the staircase rules out dependence on the phase. Finally, shifted barriers extend uniform convergence to every large time.

Section~\ref{sec:explicit} gives the finite bounds. Section~\ref{sec:triangle} derives the area law for interleaved thresholds. Section~\ref{sec:a064660} counts distinct parts and proves the integer certificate. Section~\ref{sec:related} discusses related work and open questions. The scripts are described in Section~\ref{sec:disclosure}.

For convenient reference across the paper, Table~\ref{tab:notation} summarizes the recurring combinatorial, geometric, and probabilistic notation.

\begin{table}[t!]
\centering
\caption{Summary of recurring notation used across Sections~\ref{sec:model}--\ref{sec:a064660}.}
\label{tab:notation}
\begin{tabular}{@{}lp{0.68\linewidth}@{}}
\toprule
Symbol & Meaning \\
\midrule
$\lambda^{(k)},\; L(k),\; D(k)$ & Nomoto partitions~\eqref{eq:nomoto}, Durfee side length (OEIS~A332755), distinct parts (OEIS~A064660) \\
$M_t(b),\; d_t,\; F_t(x)$ & Maximum solvable $|U|$ for $|D|=b$ in $t$ steps; $d_t=L(t+1)$; step function $M_t(\lceil x\rceil)$ \\
$T(n),\; T_\triangle(n),\; N_t^\triangle$ & Worst-case queries for disjoint $U\times D$ and triangular $D<U$; triangular capacity \\
$\phi_t,\; \phi_t^\top,\; \cT,\; \cA$ & Unit-area profile, transpose, nonlinear map and linear average \\
$a,\; C_*,\; G_*(z),\; B(n)$ & Half the natural logarithm of $2$, limiting peak density, Gaussian density and query baseline \\
$H_t(u),\; f_t(u),\; W_t(X)$ & Twice the boundary log-radius, polar-log density $e^{H_t}$, log-abscissa density $e^X\phi_t(e^X)$ \\
$h_t,\; \delta_t,\; D_t^\circ$ & Differential entropy $-\int f_t\ln f_t$, entropy increment $h_{t+1}-h_t$, Fisher residual \\
$h_t^\pm,\; H_t^\pm,\; b_t^\pm$ & Symmetric inner ($-$) and outer ($+$) barrier envelopes, profiles, and densities \\
\bottomrule
\end{tabular}
\end{table}

\section{Hysteresis queries and the stone game}\label{sec:model}

\begin{figure}[t!]
\centering
\resizebox{0.96\linewidth}{!}{%
\begin{tikzpicture}[>=stealth, font=\footnotesize]
  \definecolor{oiBlue}{HTML}{0072B2}
  \definecolor{oiVerm}{HTML}{D55E00}
  \definecolor{oiTeal}{HTML}{009E73}
  \definecolor{oiGray}{HTML}{555555}
  \definecolor{oiFillB}{HTML}{DCEAF5}
  \definecolor{oiFillV}{HTML}{FCE4D6}
  \definecolor{oiFillT}{HTML}{D8F0E8}

  \node[anchor=west, font=\small\bfseries] at (0.0, 8.35) {(a) Hysteresis switch queries ($n=3$, starting in state \textnormal{\textsc{low}})};

  \begin{scope}[shift={(1.0, 5.10)}]
    \node[font=\footnotesize\bfseries] at (1.20, 2.75) {Disjoint: $U\times D$ ($T(3)=5$)};
    \fill[oiFillV] (0, 0) rectangle (2.4, 0.8);
    \fill[oiFillB] (0, 0.8) rectangle (2.4, 2.4);
    \draw[step=0.8cm, oiGray, thin] (0,0) grid (2.4,2.4);
    \draw[oiVerm, very thick, dashed] (-0.15, 0.8) -- (2.55, 0.8);
    \node[oiVerm, anchor=west, font=\footnotesize] at (2.60, 0.8) {$v$};
    \foreach \i/\lbl in {0.4/$d_1$, 1.2/$d_2$, 2.0/$d_3$} {\node[font=\scriptsize] at (\i, -0.26) {\lbl};}
    \foreach \j/\lbl in {0.4/$u_1$, 1.2/$u_2$, 2.0/$u_3$} {\node[font=\scriptsize] at (-0.30, \j) {\lbl};}
    \node[oiVerm, font=\scriptsize, fill=oiFillV, inner sep=1.8pt, rounded corners=1pt] at (1.20, 0.40) {flip $\to$\textsc{high}};
    \node[oiBlue, font=\scriptsize, fill=oiFillB, inner sep=1.8pt, rounded corners=1pt] at (1.20, 1.60) {stay \textsc{low}};
    \node[font=\scriptsize, oiGray] at (1.20, -0.64) {all $9$ pairs feasible ($d_3 < u_1$)};
  \end{scope}

  \begin{scope}[shift={(7.0, 5.10)}]
    \node[font=\footnotesize\bfseries] at (1.20, 2.75) {Triangular: $1\le D<U\le 3$ ($T_\triangle(3)=3$)};
    \fill[black!7] (0,0) rectangle (2.4,0.8);
    \fill[black!7] (0.8,0.8) rectangle (2.4,1.6);
    \fill[black!7] (1.6,1.6) rectangle (2.4,2.4);
    \fill[oiFillV] (0, 0.8) rectangle (0.8, 1.6);
    \fill[oiFillB] (0, 1.6) rectangle (1.6, 2.4);
    \draw[step=0.8cm, oiGray, thin] (0,0) grid (2.4,2.4);
    \draw[black!60, thick] (0,0) -- (2.4,2.4);
    \draw[oiVerm, very thick, dashed] (-0.15, 1.6) -- (2.55, 1.6);
    \node[oiVerm, anchor=west, font=\footnotesize] at (2.60, 1.6) {$v$};
    \foreach \i/\lbl in {0.4/$1$, 1.2/$2$, 2.0/$3$} {\node[font=\scriptsize] at (\i, -0.26) {\lbl};}
    \foreach \j/\lbl in {0.4/$1$, 1.2/$2$, 2.0/$3$} {\node[font=\scriptsize] at (-0.26, \j) {\lbl};}
    \node[oiVerm, font=\scriptsize, fill=oiFillV, inner sep=1.2pt] at (0.40, 1.20) {flip};
    \node[oiBlue, font=\scriptsize, fill=oiFillB, inner sep=1.5pt] at (0.80, 2.00) {stay};
    \node[font=\scriptsize, oiGray, rotate=45, fill=black!7, inner sep=1pt] at (1.58, 1.18) {$D=U$};
    \node[font=\scriptsize, oiGray] at (1.20, -0.64) {$\binom{3}{2}=3$ feasible pairs};
  \end{scope}

  \node[anchor=west, font=\small\bfseries] at (0.0, 3.85) {(b) Iterated conjugate-sum Ferrers diagrams $\lambda^{(k+1)}=\lambda^{(k)}+(\lambda^{(k)})^*$};

  \begin{scope}[shift={(0.85, 0.35)}, scale=0.48]
    \fill[oiFillB] (0, 4) rectangle (1, 5);
    \draw[oiBlue, thick] (0, 4) rectangle (1, 5);
    \node[font=\footnotesize] at (0.5, 5.65) {$\lambda^{(1)}=(1)$};
    \node[font=\scriptsize, oiGray] at (0.5, -0.65) {$L(1)=1$};

    \draw[->, oiGray, thick] (2.0, 4.45) -- (3.3, 4.45);

    \begin{scope}[shift={(4.1, 0)}]
      \fill[oiFillB] (0, 4) rectangle (1, 5);
      \fill[oiFillT] (0, 3) rectangle (1, 4);
      \draw[black!75, thin] (0,3) grid (1,5);
      \draw[oiBlue, thick] (0,4) rectangle (1,5);
      \node[font=\footnotesize] at (0.5, 5.65) {$\lambda^{(2)}=(1,1)$};
      \node[font=\scriptsize, oiGray] at (0.5, -0.65) {$L(2)=1$};
    \end{scope}

    \draw[->, oiGray, thick] (6.1, 4.45) -- (7.4, 4.45);

    \begin{scope}[shift={(8.2, 0)}]
      \fill[oiFillB] (0, 4) rectangle (1, 5);
      \fill[oiFillT] (1, 4) rectangle (2, 5);
      \fill[oiFillT] (0, 2) rectangle (1, 4);
      \draw[black!75, thin] (0,4) grid (2,5);
      \draw[black!75, thin] (0,2) grid (1,4);
      \draw[oiBlue, thick] (0,4) rectangle (1,5);
      \node[font=\footnotesize] at (1.0, 5.65) {$\lambda^{(3)}=(2,1,1)$};
      \node[font=\scriptsize, oiGray] at (1.0, -0.65) {$L(3)=1$};
    \end{scope}

    \draw[->, oiGray, thick] (11.2, 4.45) -- (12.5, 4.45);

    \begin{scope}[shift={(13.3, 0)}]
      \fill[oiFillB] (0, 3) rectangle (2, 5);
      \fill[oiFillT] (2, 4) rectangle (3, 5);
      \fill[oiFillT] (0, 0) rectangle (1, 3);
      \draw[black!75, thin] (0,4) grid (3,5);
      \draw[black!75, thin] (0,3) grid (2,4);
      \draw[black!75, thin] (0,0) grid (1,3);
      \draw[oiBlue, very thick] (0,3) rectangle (2,5);
      \node[font=\footnotesize] at (1.5, 5.65) {$\lambda^{(4)}=(3,2,1,1,1)$};
      \node[font=\scriptsize, oiBlue] at (1.5, -0.65) {$L(4)=2$};
    \end{scope}
  \end{scope}

  \begin{scope}[shift={(0.85, -0.52)}]
    \fill[oiFillB] (0, 0) rectangle (0.34, 0.24);
    \draw[oiBlue, thick] (0, 0) rectangle (0.34, 0.24);
    \node[anchor=west, font=\scriptsize] at (0.44, 0.12) {Durfee square $L(k)\times L(k)$};
    \fill[oiFillT] (4.85, 0) rectangle (5.19, 0.24);
    \draw[black!75, thin] (4.85, 0) rectangle (5.19, 0.24);
    \node[anchor=west, font=\scriptsize] at (5.29, 0.12) {remaining cells ($|\lambda^{(k)}|=2^{k-1}$)};
  \end{scope}
\end{tikzpicture}%
}
\caption{A low-state query and the first four partitions. (a) Columns index falling thresholds and rows index rising thresholds. The cuts are $u_1\le v<u_2$ on the left and $2\le v<3$ on the right. The two problems have $9$ and $3$ feasible pairs, with $T(3)=5$ and $T_\triangle(3)=3$, respectively. (b) The shaded Durfee squares have sides $1,1,1,2$, so $T(2)=3$.}
\label{fig:switch_ferrers}
\end{figure}
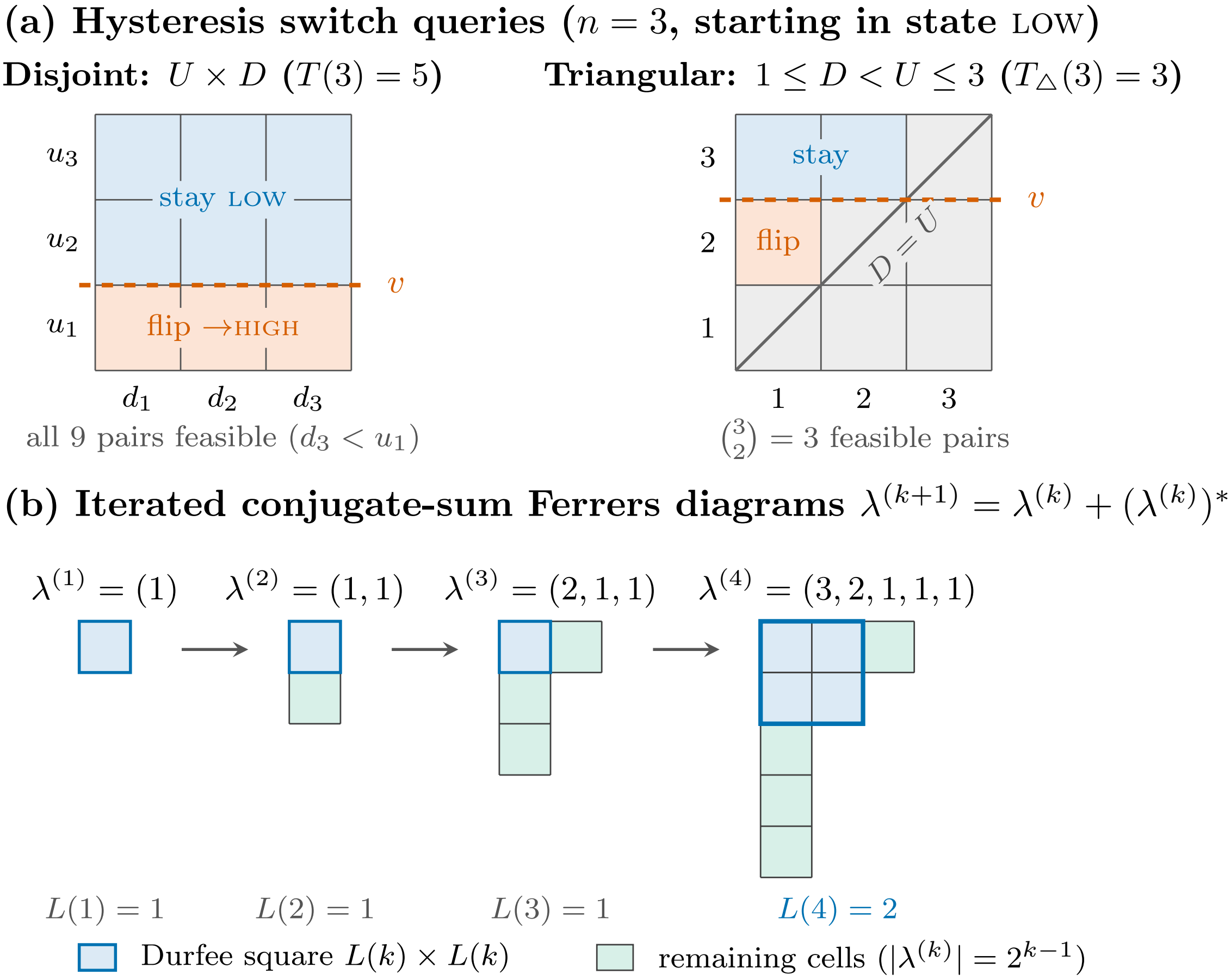

Figure~\ref{fig:switch_ferrers} shows how a query divides the feasible pairs when $n=3$. The first four partitions illustrate the identity $d_t=L(t+1)$ proved below.

In this section $U=\{u_1<\cdots<u_a\}$ and $D=\{d_1<\cdots<d_b\}$ denote the candidate sets, and $(u,d)\in U\times D$ denotes the unknown pair. Here $a$ is a cardinality. We resume the convention $a=\frac12\ln2$ in Section~\ref{sec:polar}. Assume $d_b<u_1$. The initial state is \textsc{low}. A deterministic strategy chooses $v\in\R$ from the preceding outputs. From \textsc{low} the relay flips if and only if $v\ge u$. From \textsc{high} it flips if and only if $v\le d$. The output is the new state.

\begin{lemma}[Cartesian-Product Invariance and State Symmetry]\label{lem:cartesian}
For any deterministic adaptive strategy:
\begin{enumerate}[label=(\roman*),leftmargin=2em]
  \item At every node of the decision tree, the set of consistent pairs has the form $A\times B$ for subsets $A\subseteq U$ and $B\subseteq D$.
  \item Starting from \textnormal{\textsc{high}} on $(U,D)$ is isomorphic to starting from \textnormal{\textsc{low}} on $(-D,-U)$.
  \item Solvability in $t$ steps from \textnormal{\textsc{low}} depends only on the cardinalities $(|A|,|B|)$.
\end{enumerate}
\end{lemma}

\begin{proof}
(i) From \textsc{low}, the high and low outputs retain $\{u\in A:u\le v\}\times B$ and $\{u\in A:u>v\}\times B$, respectively. From \textsc{high}, the high output retains $A\times\{d\in B:d<v\}$ and the low output retains $A\times\{d\in B:d\ge v\}$. Each branch is a Cartesian product.

(ii) Negating voltages $v\mapsto -v$ preserves the disjointness condition ($-u_1<-d_b$) and transforms $v\le d$ into $(-v)\ge(-d)$, interchanging $\textsc{high}$ and $\textsc{low}$.

(iii) Since $\max B<\min A$ guarantees that every pair in $A\times B$ satisfies $d<u$, the feasible set remains a full Cartesian product; choosing $v\in\R$ can separate any prefix of $A$ of size $m_1\in\{0,1,\dots,|A|\}$ from the complementary suffix of size $|A|-m_1$, independently of numerical spacings. Induction on $t$ yields (iii).
\end{proof}

\begin{corollary}[Hysteresis Width in the Disjoint Model]\label{cor:width_disjoint}
For $|U|=|D|=n$ in the disjoint model, identifying $u-d$ alone has the same worst-case cost $T(n)$ as identifying $(u,d)$.
\end{corollary}

\begin{proof}
By Lemma~\ref{lem:cartesian}(i), a nonempty leaf is a product $A\times B$. If either factor has two distinct elements, varying that coordinate alone changes $u-d$. Thus a leaf determines the width exactly when it determines the pair.
\end{proof}

For integers $t\ge 0$ and $b\ge 1$, let $M_t(b)$ be the maximum integer $a\ge 0$ such that a $\textsc{low}$-initialized instance with $|U|=a$ and $|D|=b$ is solvable in at most $t$ steps (empty instances with $a=0$ are vacuously solvable). Since $t$ binary queries have at most $2^t$ leaves, every solvable instance satisfies $ab\le 2^t$, so $M_t(b)$ is finite and vanishes for all $b>2^t$.

\begin{proposition}[Recurrence and Self-Contained Equivalence to $L(t+1)$]\label{prop:equiv}
We have $M_0(1)=1$, $M_0(b)=0$ for $b\ge 2$, and for all $t\ge 0$ and $b\ge 1$,
\begin{equation}\label{eq:Mt_rec}
  M_{t+1}(b) = M_t(b) + \#\{j\ge 1 : M_t(j)\ge b\}.
\end{equation}
Moreover, $M_t = (\lambda^{(t+1)})^*$ for Nomoto's sequence~\eqref{eq:nomoto}, and
\begin{equation}\label{eq:dt_Lt}
  d_t := \max\{b\ge 1 : M_t(b)\ge b\} = L(t+1), \qquad T(n) = \min\{t\ge 0 : d_t\ge n\}.
\end{equation}
\end{proposition}

\begin{proof}
At $t=0$, solvability requires $ab\le 1$, giving $M_0(1)=1$ and $M_0(b)=0$ for $b\ge 2$. Discarding candidates never increases worst-case cost, so $M_t(b)$ is non-increasing in $b\ge 1$; hence $\{j\ge 1:M_t(j)\ge b\}=\{1,\dots,k_t(b)\}$ where $k_t(b):=\#\{j\ge 1:M_t(j)\ge b\}$.

For $t\to t+1$, a first query on a nonempty instance $(a,b)$ cuts $U$ into a stay-$\textsc{low}$ suffix of size $a_0\ge 0$ and a flip-$\textsc{high}$ prefix of size $a_1\ge 0$ with $a_0+a_1=a$. The stay-$\textsc{low}$ branch is solvable in $t$ steps iff $a_0\le M_t(b)$, and by Lemma~\ref{lem:cartesian}(ii) the flip-$\textsc{high}$ branch is solvable in $t$ steps iff $a_1=0$ or $b\le M_t(a_1)$, i.e., $a_1\le k_t(b)$. Conversely, if $M_t(b)+k_t(b)>0$, choosing $a_0=M_t(b)$ and $a_1=k_t(b)$ is realized by an appropriate voltage cut (a forced flip if $a_0=0$ or forced stay if $a_1=0$); if $M_t(b)=k_t(b)=0$, the empty instance $a=0$ is vacuously solvable. Maximizing $a_0+a_1$ yields~\eqref{eq:Mt_rec} (cf.~\cite{dxdy2013,Taylor2014}).

For any two partitions $\lambda,\mu$, counting parts of size at least $b$ gives the one-line identity $(\lambda+\mu)^*_b = \#\{i:\lambda_i\ge b\} + \#\{j:\mu_j\ge b\} = \lambda^*_b + \mu^*_b$. Applying this to~\eqref{eq:nomoto} shows that $\mu^{(t)}:=(\lambda^{(t+1)})^*$ satisfies $\mu^{(0)}=(1)=M_0$ and $\mu^{(t+1)}_b = \mu^{(t)}_b + (\mu^{(t)})^*_b = \mu^{(t)}_b + \#\{j\ge 1:\mu^{(t)}_j\ge b\}$. By induction, $M_t=(\lambda^{(t+1)})^*$.

We now prove by induction that, for $a,b\ge1$, the players can exchange messages from alphabets of sizes $(a,b)$ with $t+1$ stones, Alice moving first, exactly when $a\le M_t(b)$. One stone permits only $a=b=1$. With $t+2$ stones, Alice always removes the first stone. Her message determines whether she keeps the next stone in the same turn or passes the turn to Bob. These choices split her alphabet into classes of sizes $a_0$ and $a_1$.

On a nonempty stay branch, shorten Alice's first turn by one stone. On a nonempty flip branch, delete her one-stone turn. The resulting games have $t+1$ stones and ordered alphabet sizes $(a_0,b)$ and $(b,a_1)$, respectively. Conversely, add one stone to Alice's first turn in the first game, or prepend a one-stone turn by Alice in the second. Bob can distinguish these cases by the length of her first turn. An empty branch imposes no condition. Thus the two bounds are $a_0\le M_t(b)$ and $a_1\le k_t(b)$. Every total up to their sum can be split accordingly. This proves the induction by~\eqref{eq:Mt_rec}. Taking equal alphabet sizes gives~\eqref{eq:dt_Lt}.
\end{proof}

\section{Autonomous Operator, Polar-Log Coordinates, and Exact Probabilistic Structure}\label{sec:polar}

For any function $F:(0,\infty)\to[0,\infty)$, define its generalized transpose
\begin{equation}\label{eq:transpose}
  F^\top(x) := \sup\bigl(\{y>0 : F(y)\ge x\}\cup\{0\}\bigr) \in [0,\infty] \qquad (x>0).
\end{equation}
By direct set inclusion $\{y>0:F(y)\ge x\}\subseteq\{y>0:G(y)\ge x\}$, we have unconditional monotonicity:
\begin{equation}\label{eq:trans_mono}
  F \le G \text{ on } (0,\infty) \;\Longrightarrow\; F^\top \le G^\top \text{ on } (0,\infty).
\end{equation}
Set $F_t(x):=M_t(\lceil x\rceil)$ for $x>0$ and $t\ge 0$. Since $M_t$ is integer-valued and non-increasing, $F_t$ is left-continuous with $F_t^\top(x)=\#\{j\ge 1:M_t(j)\ge\lceil x\rceil\}$, so~\eqref{eq:Mt_rec} becomes the exact pointwise identity
\begin{equation}\label{eq:Ft_rec}
  F_{t+1} = F_t + F_t^\top \qquad (t\ge 0),
\end{equation}
and $\sup\{x>0:F_t(x)\ge x\}=d_t$, matching~\eqref{eq:dt_Lt} via the generalized transpose~\eqref{eq:transpose}.

Recall $a=\frac12\ln 2$ ($e^a=\sqrt{2}$, $e^{2a}=2$, $e^{-a}=\frac12 e^a$). Define the normalized left-continuous step functions
\begin{equation}\label{eq:phi_def}
  \phi_t(x) := 2^{-(t+1)/2} F_t\!\left(2^{(t-1)/2} x\right) \qquad (x>0,\; t\ge 0).
\end{equation}
Then $\phi_0(x)=2^{-1/2}\one_{(0,\sqrt{2}]}(x)$, $\phi_1(x)=\one_{(0,1]}(x)$, $\phi_t^\top(x)=2^{-(t-1)/2}F_t^\top(2^{(t+1)/2}x)$, and~\eqref{eq:Ft_rec} transforms into the exact autonomous evolution
\begin{equation}\label{eq:T_def}
  \phi_{t+1}(x) = (\cT\phi_t)(x) := \tfrac{1}{2}\Bigl[e^a\phi_t(e^a x) + e^{-a}\phi_t^\top(e^{-a}x)\Bigr].
\end{equation}

\begin{lemma}[Properties of $\cT$]\label{lem:T_props}
For integrable non-increasing functions $\phi,\psi:(0,\infty)\to[0,\infty)$ and any $\lambda>0$, let $(S_\lambda\phi)(x):=\lambda\phi(x/\lambda)$ denote isotropic planar scaling. Then:
\begin{enumerate}[label=(\roman*),leftmargin=2em]
  \item \emph{Monotonicity:} $\phi\le\psi \implies \cT\phi\le\cT\psi$.
  \item \emph{$1$-Homogeneity:} $\cT(S_\lambda\phi)=S_\lambda(\cT\phi)$ (note that vertical multiplication alone does not commute with $\cT$).
  \item \emph{Area conservation and $L^1$-contraction:} $\int_0^\infty \cT\phi=\int_0^\infty\phi$ and $\|\cT\phi-\cT\psi\|_{L^1}\le\|\phi-\psi\|_{L^1}$. In particular, $\int_0^\infty\phi_t(x)\,dx=1$ for all $t\ge 0$.
  \item \emph{Reduction on symmetric functions:} If $h=h^\top$, then $\cT h = \cA h$, where
  \begin{equation}\label{eq:A_def}
    (\cA h)(x) := \tfrac{1}{2}\Bigl[e^a h(e^a x) + e^{-a} h(e^{-a} x)\Bigr].
  \end{equation}
\end{enumerate}
\end{lemma}

\begin{proof}
(i) follows from~\eqref{eq:trans_mono}, and (ii) from $(S_\lambda\phi)^\top=S_\lambda(\phi^\top)$. For (iii), up to measure-zero boundary graphs, the hypographs $\Omega_{\phi^\top}$ and $\Omega_{\psi^\top}$ are reflections across $y=x$ of $\Omega_\phi$ and $\Omega_\psi$, so $\|\phi^\top-\psi^\top\|_{L^1}=\Area(\Omega_{\phi^\top}\triangle\Omega_{\psi^\top})=\Area(\Omega_\phi\triangle\Omega_\psi)=\|\phi-\psi\|_{L^1}$. Substituting $u=e^{\pm a}x$ gives $\int\cT\phi=\frac12\int\phi+\frac12\int\phi^\top=\int\phi$ and $\|\cT\phi-\cT\psi\|_{L^1}\le\frac12\|\phi-\psi\|_{L^1}+\frac12\|\phi^\top-\psi^\top\|_{L^1}=\|\phi-\psi\|_{L^1}$. Since $\int\phi_0=1$, $\int\phi_t=1$ for all $t\ge 0$. (iv) is immediate.
\end{proof}

We introduce \emph{polar-log coordinates} on $(0,\infty)^2$:
\[
  (x,y) = (e^{u+r},\,e^{-u+r}), \qquad u=\tfrac{1}{2}\ln(x/y)\in\R,\quad r=\tfrac{1}{2}\ln(xy)\in\R,
\]
with Jacobian determinant $2e^{2r}$. Let $\mathcal{C}$ be the class of non-increasing left-continuous functions $\phi:(0,\infty)\to[0,\infty)$ of finite area whose relatively closed hypograph $\Omega_\phi:=\{(x,y)\in(0,\infty)^2:y\le\phi(x)\}$ contains $(0,\delta]^2$ for some $\delta>0$. For every $\phi\in\mathcal{C}$ and $u\in\R$, the ray $x/y=e^{2u}$ meets $\partial\Omega_\phi$ at a unique finite radius $r=\frac12 H_\phi(u)$, where
\begin{equation}\label{eq:Hphi_def}
  H_\phi(u) := 2\sup\bigl\{r\in\R : \phi(e^{u+r})\ge e^{-u+r}\bigr\} \in \R.
\end{equation}
By~\eqref{eq:Hphi_def}, for $\phi,\psi\in\mathcal{C}$ we have $\phi\le\psi\iff H_\phi\le H_\psi$, $H_{\phi^\top}(u)=H_\phi(-u)$, and $H_{S_\lambda\phi}(u)=H_\phi(u)+2\ln\lambda$. Moreover, $H_\phi$ is always $2$-Lipschitz:
\begin{equation}\label{eq:2lip}
  |H_\phi(u)-H_\phi(v)| \;\le\; 2|u-v| \qquad (\forall u,v\in\R).
\end{equation}
Indeed, if $(e^{u+r},e^{-u+r})\in\Omega_\phi$, then lowering $r$ to $r':=r-|u-v|$ on ray $v$ gives $v+r'\le u+r$ and $-v+r'\le -u+r$, so $(e^{v+r'},e^{-v+r'})\in\Omega_\phi$ by downward-leftward closure, giving $H_\phi(v)\ge H_\phi(u)-2|u-v|$; symmetry yields~\eqref{eq:2lip}.

\begin{figure}[t!]
\centering
\input{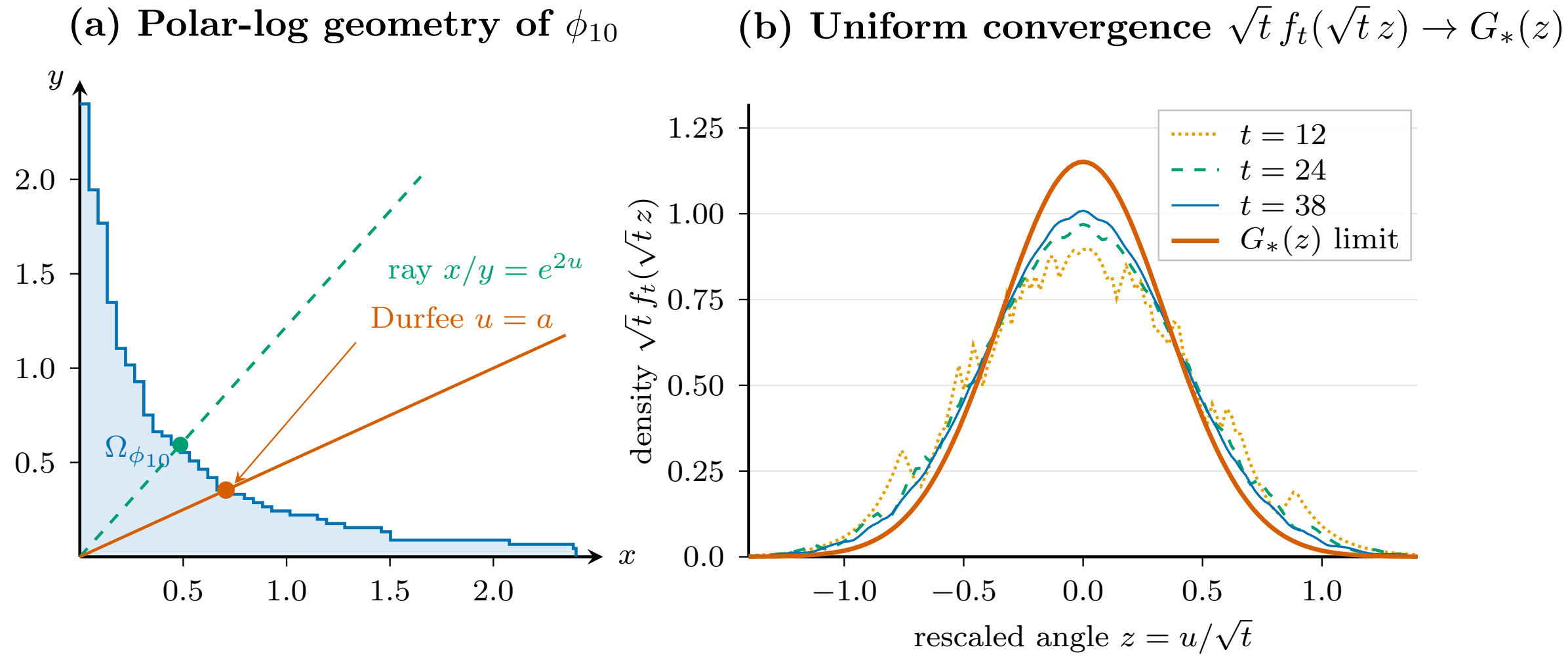}
\caption{Polar-log coordinates and rescaled densities. (a) The unit-area diagram for $t=10$ is shown within $[0,2.4]^2$. The rays have $u=-0.10$ and $u=a$. The latter meets the boundary at $(1/\sqrt2,1/(2\sqrt2))$. (b) The lines join samples of $\sqrt t\,f_t(\sqrt t\,z)$ for $t=12,24,38$ and of $G_*(z)$ at intervals of $0.02$ on $[-1.4,1.4]$.}
\label{fig:polar_gaussian}
\end{figure}

Figure~\ref{fig:polar_gaussian} shows two rays through the normalized diagram and compares three rescaled densities with the limit in Theorem~\ref{thm:exact}.

For any $\phi\in\mathcal{C}$, define its log-abscissa density $W_\phi(X):=e^X\phi(e^X)$ and polar-log density $f_\phi(u):=e^{H_\phi(u)}$. For $\phi_t$, abbreviate $H_t:=H_{\phi_t}$, $f_t:=f_{\phi_t}$, $W_t:=W_{\phi_t}$, and let $W_t^\top:=W_{\phi_t^\top}$ denote the log-abscissa density of the transposed diagram $\phi_t^\top$ (not a generalized inverse of $W_t$).

\begin{theorem}[Polar-Log, Layer-Cake Equimeasurability, and Exact Probabilistic Identities]\label{thm:polar}
Let $\phi,\psi\in\mathcal{C}$ and $t\ge 0$.
\begin{enumerate}[label=(\roman*),leftmargin=2em]
  \item \emph{Level-set equimeasurability and layer-cake formula:} For every $\lambda>0$ and $X\in\R$,
  \begin{equation}\label{eq:level_set}
    W_\phi(X) \ge \lambda \;\Longleftrightarrow\; f_\phi\bigl(X - \tfrac{1}{2}\ln\lambda\bigr) \ge \lambda.
  \end{equation}
  Consequently, $W_\phi$ and $f_\phi$ are equimeasurable with respect to Lebesgue measure on $\R$, $\|W_\phi-W_\psi\|_{L^1}=\|f_\phi-f_\psi\|_{L^1}$, $\int W_\phi\ln W_\phi=\int f_\phi\ln f_\phi$, and for every bounded measurable test function $\eta:\R\to\R$,
  \begin{equation}\label{eq:layer_cake}
    \int_{\R} \eta(u) f_\phi(u)\,du = \int_{\R}\int_0^{W_\phi(X)} \eta\bigl(X-\tfrac{1}{2}\ln\lambda\bigr)\,d\lambda\,dX.
  \end{equation}
  \item \emph{Probability density and exact Durfee identity:} $\int_{-\infty}^\infty f_t(u)\,du = 1$, $f_t(u)=O_t(e^{-2|u|})$, and
  \begin{equation}\label{eq:exact_durfee}
    d_t = 2^{t/2} e^{\frac{1}{2}H_t(a)} = 2^{t/2}\sqrt{f_t(a)}.
  \end{equation}
  \item \emph{Characteristic functions and moments.} Let $\Theta_t$ have density $f_t$ and write $h_t=-\int f_t\ln f_t\,du$. Define
  \[
    \Xi_t=\Theta_t+\tfrac12 H_t(\Theta_t),\qquad
    \Upsilon_t=-\Theta_t+\tfrac12 H_t(\Theta_t).
  \]
  For $\xi\in\R$ and $t\ge0$ we have
  \begin{align}
    \E\bigl[e^{i\xi\Xi_{t+1}}\bigr] &= \tfrac{1}{2}e^{-ia\xi}\E\bigl[e^{i\xi\Xi_t}\bigr] + \tfrac{1}{2}e^{ia\xi}\E\bigl[e^{i\xi\Upsilon_t}\bigr], \label{eq:cf_rec}\\
    \E[\Theta_{t+1}] &= \tfrac{1}{2}(h_{t+1}-h_t), \label{eq:entropy_drift}\\
    \E[\Xi_{t+1}^2] &= \E[\Theta_t^2] + \tfrac{1}{4}\E[H_t(\Theta_t)^2] - 2a\,\E[\Theta_t] + a^2. \label{eq:second_moment}
  \end{align}
  \item \emph{Exact entropy increase:} Setting $A(X):=W_t(X+a)$, $B(X):=W_t^\top(X-a)$, $C(X):=W_{t+1}(X)=\frac12(A+B)$, and $q:=(A-B)/(2C)$ (with $q=0$ when $C=0$), we have
  \begin{equation}\label{eq:entropy_inc}
    \delta_t := h_{t+1}-h_t = \int_{\R} C(X) I(q(X))\,dX \;\ge\; 0,
  \end{equation}
  where $I(q):=\frac12[(1+q)\ln(1+q)+(1-q)\ln(1-q)]$ (with $0\ln 0:=0$) satisfies $\frac12 q^2 \le I(q) \le q^2$ on $[-1,1]$.
\end{enumerate}
\end{theorem}

\begin{proof}
(i) Both sides of~\eqref{eq:level_set} express the exact condition $(e^X,\lambda e^{-X})\in\Omega_\phi$, since $(e^X,\lambda e^{-X})$ has polar-log coordinates $u=X-\frac12\ln\lambda$ and $r=\frac12\ln\lambda$. For fixed $\lambda>0$, the slice $\{X:W_\phi(X)\ge\lambda\}$ is therefore a translate by $+\frac12\ln\lambda$ of $\{u:f_\phi(u)\ge\lambda\}$, which immediately yields equimeasurability, equality of $L^1$-distances (integrating the Lebesgue measure of symmetric differences of slices over $\lambda>0$), $\int W_\phi\ln W_\phi=\int f_\phi\ln f_\phi$, and~\eqref{eq:layer_cake} via Tonelli/Fubini after substituting $u=X-\frac12\ln\lambda$.

(ii) Integrating $2e^{2r}\,dr\,du$ over $\Omega_{\phi_t}=\{(u,r):r\le H_t(u)/2\}$ gives $\int f_t(u)\,du = \Area(\Omega_{\phi_t}) = 1$. Since $\phi_t$ is a finite staircase with positive height $Y_{\max}$ near $0$ and bounded support $(0,X_{\max}]$, $H_t(u)=2\ln Y_{\max}+2u$ for sufficiently negative $u$ and $H_t(u)=2\ln X_{\max}-2u$ for sufficiently positive $u$, giving $f_t(u)=O_t(e^{-2|u|})$. At $u=a$, $\phi_t(e^{a+r})\ge e^{-a+r}\iff F_t(2^{t/2}e^r)\ge 2^{t/2}e^r$, so taking the supremum over $r$ yields~\eqref{eq:exact_durfee}.

(iii) Let $(U_t,V_t)\sim\Unif(\Omega_{\phi_t})$ and put $A_t:=\ln U_t$, $B_t:=\ln V_t$. Then $A_t\sim W_t$ and $B_t\sim W_t^\top$. Multiplying~\eqref{eq:T_def} by $x=e^X$ gives
\begin{equation}\label{eq:Wt_rec}
  W_{t+1}(X) = \tfrac{1}{2}W_t(X+a) + \tfrac{1}{2}W_t^\top(X-a),
\end{equation}
so $A_{t+1}$ has the exact mixture law $\frac12\mathcal{L}(A_t-a)+\frac12\mathcal{L}(B_t+a)$. Writing $(U_t,V_t)=(e^{\Theta_t+R_t},e^{-\Theta_t+R_t})$ and $E:=\frac12 H_t(\Theta_t)-R_t\ge 0$, the joint density of $(\Theta_t,E)$ is $2e^{2R_t}=f_t(\Theta_t)\cdot 2e^{-2E}$, so $\Theta_t\sim f_t$ and $E\sim\Exp(2)$ are independent, with $A_t=\Xi_t-E$ and $B_t=\Upsilon_t-E$. Taking characteristic functions and cancelling $\E[e^{-i\xi E}]=2/(2+i\xi)\neq 0$ yields~\eqref{eq:cf_rec}. Exponential tail decay of $f_t$ guarantees finiteness of all moments, so differentiating~\eqref{eq:cf_rec} once and twice at $\xi=0$ yields~\eqref{eq:entropy_drift} and~\eqref{eq:second_moment}.

(iv) Note that $A=W_t(\cdot+a)$ and $B=W_t^\top(\cdot-a)$ are the log-abscissa densities of $e^a\phi_t(e^a x)$ and $e^{-a}\phi_t^\top(e^{-a}x)$, whose polar-log densities are $R(u):=f_t(u+a)$ and $S(u):=f_t(a-u)=R(-u)$. By equimeasurability (i), $\int A\ln A=\int B\ln B=\int f_t\ln f_t=-h_t$ and $\int C\ln C=-h_{t+1}$. Substituting $A=C(1+q)$ and $B=C(1-q)$ into $h_{t+1}-h_t=\int[\frac12(A\ln A+B\ln B)-C\ln C]\,dX$ gives~\eqref{eq:entropy_inc}. On $(-1,1)$, $I(0)=I'(0)=0$ and $I''(q)=(1-q^2)^{-1}\ge 1$ imply $I(q)\ge\frac12 q^2$, while $\ln(1\pm q)\le\pm q$ implies $I(q)\le q^2$ (both extend continuously to $q=\pm 1$).
\end{proof}

\section{Symmetric Barrier Envelopes and Global Prior Bounds}\label{sec:barriers}

We construct two explicit symmetric barrier families $h_t^\pm=(h_t^\pm)^\top$ ($\varepsilon=-1$ for the inner barrier $h_t^-$, $\varepsilon=+1$ for the outer barrier $h_t^+$) with parameters given in Table~\ref{tab:barriers}.

\begin{table}[t!]
\centering
\caption{Parameters for the inner ($\varepsilon=-1$) and outer ($\varepsilon=+1$) symmetric barrier envelopes.}
\label{tab:barriers}
\begin{tabular}{lcccc}
\toprule
Barrier & $\varepsilon$ & $P$ & $G(s)$ ($0\le s\le P$) & $G''(s)$ and lower bound $m_0$ \\
\midrule
Inner ($-$) & $-1$ & $2$ & $\dfrac{a^2 s^2}{2(1+s)}$ & $\dfrac{a^2}{(1+s)^3} \ge \dfrac{a^2}{27}$ \\[8pt]
Outer ($+$) & $+1$ & $\dfrac{1}{2}$ & $\dfrac{a^2 s^2(1+s)}{2}$ & $a^2(1+3s) \ge a^2$ \\
\bottomrule
\end{tabular}
\end{table}

Set $g_\pm(p):=G_\pm(|p|)$ on $[-P_\pm,P_\pm]$ (suppressing the $\pm$ index when treating a fixed regime).

\begin{lemma}[Regularity of $g$ and Barrier Profiles]\label{lem:regularity}
In both regimes of Table~\ref{tab:barriers}:
\begin{enumerate}[label=(\roman*),leftmargin=2em]
  \item $g\in C^{2,1}([-P,P])$ with $g'(0)=0$, $g''(0)=a^2$, $g''(p)=G''(|p|)\ge m_0>0$, and $\Lip(g'')\le 3a^2$.
  \item Fix $M>0$ and define for $t\ge 1$ and $u\in\R$:
  \begin{equation}\label{eq:Ht_bar}
    B_t^\varepsilon := -\tfrac{1}{2}\ln t - \varepsilon M t^{-1/2}, \qquad
    J_t^\varepsilon(u) := \min_{|p|\le P}\bigl\{pu + t g(p)\bigr\}, \qquad
    H_t^\varepsilon(u) := B_t^\varepsilon + J_t^\varepsilon(u).
  \end{equation}
  Then the minimizer $p_t(u)$ is unique, $H_t^\varepsilon\in C^1(\R)$ is even and concave with $(H_t^\varepsilon)'(u)=p_t(u)$, and $p_t$ is non-increasing and $1/(tm_0)$-Lipschitz with $G'(|p_t(u)|)=\min\{|u|/t,G'(P)\}$.
\end{enumerate}
\end{lemma}

\begin{proof}
(i) Direct differentiation yields $G_-'(s)=\frac{a^2 s(s+2)}{2(1+s)^2}$, $G_-''(s)=\frac{a^2}{(1+s)^3}$ and $G_+'(s)=a^2(s+\frac32 s^2)$, $G_+''(s)=a^2(1+3s)$. Since $G'(0)=0$, $g\in C^1([-P,P])$ with $g'(p)=\sgn(p)G'(|p|)$ odd, so $\lim_{p\to 0}g'(p)/p=\lim_{s\to 0^+}G'(s)/s=G''(0^+)=a^2$; thus $g\in C^2([-P,P])$. On $[0,P]$, $|G'''(s)|\le 3a^2$, so $g''$ is $3a^2$-Lipschitz.

(ii) Strict convexity of $p\mapsto pu+tg(p)$ gives unique $p_t(u)$ solving $g'(p)=-u/t$ when $|u|\le tG'(P)$ and $p_t(u)=-\sgn(u)P$ otherwise. Since $g''\ge m_0$, $(g')^{-1}$ is $1/m_0$-Lipschitz and clamping preserves the Lipschitz bound $1/(tm_0)$. Left/right difference quotients of the minimum give $(H_t^\varepsilon)'(u)=p_t(u)$.
\end{proof}

Define $X_t^\varepsilon(u):=\exp(u+\frac12 H_t^\varepsilon(u))$, $Y_t^\varepsilon(u):=\exp(-u+\frac12 H_t^\varepsilon(u))$, $\Omega_t^\varepsilon:=\bigcup_{u\in\R}(0,X_t^\varepsilon(u)]\times(0,Y_t^\varepsilon(u)]$, and
\begin{equation}\label{eq:ht_def}
  h_t^\varepsilon(x) := \sup\bigl(\{Y_t^\varepsilon(u) : u\in\R,\; X_t^\varepsilon(u)\ge x\}\cup\{0\}\bigr) \qquad (x>0).
\end{equation}

\begin{lemma}[Closed Hypograph, Symmetry, and Polar-Log Profile]\label{lem:geom}
For every $t\ge 1$ and $M>0$:
\begin{enumerate}[label=(\roman*),leftmargin=2em]
  \item \emph{Outer envelope ($\varepsilon=+1$, $P=1/2$):} $X_t^+:\R\to(0,\infty)$ is a strictly increasing bijection and $Y_t^+$ is strictly decreasing. For every $x>0$, $h_t^+(x)=Y_t^+((X_t^+)^{-1}(x))\in(0,\infty)$, and $h_t^+$ is continuous on $(0,\infty)$.
  \item \emph{Inner envelope ($\varepsilon=-1$, $P=2$):} Let $u_{*,t}:=tG_-'(2)=\frac49 a^2 t$ and $X_{\max,t}:=\exp(\frac12 B_t^-+\frac12 tG_-(2))$. Then $X_t^-$ maps $(-\infty,u_{*,t}]$ strictly increasingly onto $(0,X_{\max,t}]$ and equals $X_{\max,t}$ on $[u_{*,t},\infty)$, while $Y_t^-$ equals $X_{\max,t}$ on $(-\infty,-u_{*,t}]$ and is strictly decreasing on $[-u_{*,t},\infty)$. For every $x\in(0,X_{\max,t}]$, there is a unique $u\in(-\infty,u_{*,t}]$ with $X_t^-(u)=x$ and $h_t^-(x)=Y_t^-(u)$; for $x>X_{\max,t}$, $h_t^-(x)=0$. In particular, $h_t^-$ is left-continuous with bounded support $(0,X_{\max,t}]$.
  \item \emph{Symmetry and polar-log profile:} In both cases, $h_t^\varepsilon\in\mathcal{C}$ with $\{(x,y)\in(0,\infty)^2:y\le h_t^\varepsilon(x)\}=\Omega_t^\varepsilon$, $(h_t^\varepsilon)^\top=h_t^\varepsilon$ pointwise on $(0,\infty)$, and $H_{h_t^\varepsilon}(u)=H_t^\varepsilon(u)$ for all $u\in\R$.
\end{enumerate}
\end{lemma}

\begin{proof}
Since $(\ln X_t^\varepsilon)'=1+\frac12 p_t$ and $(\ln Y_t^\varepsilon)'=-1+\frac12 p_t$, parts (i) and (ii) follow directly from the sign and endpoints of $p_t(u)$. In both cases, whenever $h_t^\varepsilon(x)>0$ the supremum in~\eqref{eq:ht_def} is attained at a parameter $u$ with $X_t^\varepsilon(u)=x$ and $Y_t^\varepsilon(u)=h_t^\varepsilon(x)$, so $\{(x,y)\in(0,\infty)^2:y\le h_t^\varepsilon(x)\}=\Omega_t^\varepsilon$. Moreover, $H_t^\varepsilon(u)\le B_t^\varepsilon + tG(P) - P|u|$ (taking $p=-\sgn(u)P$ in~\eqref{eq:Ht_bar}) ensures finite area $\int e^{H_t^\varepsilon(u)}\,du<\infty$, and $X_t^\varepsilon(0)=Y_t^\varepsilon(0)=e^{B_t^\varepsilon/2}>0$ gives $(0,e^{B_t^\varepsilon/2}]^2\subseteq\Omega_t^\varepsilon$, so $h_t^\varepsilon\in\mathcal{C}$. Evenness of $H_t^\varepsilon$ gives $X_t^\varepsilon(-u)=Y_t^\varepsilon(u)$, so $(x,y)\in\Omega_t^\varepsilon\iff(y,x)\in\Omega_t^\varepsilon$, whence $(h_t^\varepsilon)^\top=h_t^\varepsilon$ pointwise. Finally, fix $u\in\R$; the ray $x/y=e^{2u}$ meets $(X_t^\varepsilon(u),Y_t^\varepsilon(u))\in\Omega_t^\varepsilon$, and any $(x,y)\in\Omega_t^\varepsilon$ \emph{on this ray} ($x/y=e^{2u}=X_t^\varepsilon(u)/Y_t^\varepsilon(u)$) lies in some $(0,X_t^\varepsilon(v)]\times(0,Y_t^\varepsilon(v)]$: if $v\ge u$ then $y\le Y_t^\varepsilon(v)\le Y_t^\varepsilon(u)$, so $xy=e^{2u}y^2\le e^{2u}Y_t^\varepsilon(u)^2=e^{H_t^\varepsilon(u)}$; if $v\le u$ then $x\le X_t^\varepsilon(v)\le X_t^\varepsilon(u)$, so $xy=e^{-2u}x^2\le e^{H_t^\varepsilon(u)}$. Thus $H_{h_t^\varepsilon}(u)=H_t^\varepsilon(u)$.
\end{proof}

We now verify the barrier inequalities. Throughout Lemmas~\ref{lem:time}--\ref{lem:horiz} and Proposition~\ref{prop:barrier}, $O_0(\cdot)$ denotes bounds whose implied constants depend only on $(P,G)$ (strictly independent of $u,t,M$), whereas $O_M(\cdot)$ allows dependence on $M$ (still independent of $u,t$). For a fixed regime and $u\in\R$, abbreviate $H_t:=H_t^\varepsilon$, $p:=p_t(u)$, $s:=|p|$, $c:=1+p/2$, and $\Delta:=H_{t+1}(u)-H_t(u)$.

\begin{lemma}[Time Increment]\label{lem:time}
Uniformly for all $u\in\R$ and $t\ge 1$,
\begin{equation}\label{eq:Delta}
  G(|p_{t+1}(u)|)\le \Delta-(B_{t+1}^\varepsilon-B_t^\varepsilon)\le G(s), \qquad
  \Delta = G(s) - \frac{1}{2t} + \frac{\varepsilon M}{2t^{3/2}} + O_0(s^2/t) + O_M(t^{-2}).
\end{equation}
\end{lemma}

\begin{proof}
Writing $s':=|p_{t+1}(u)|$, checking the three positions of $|u|$ relative to $tG'(P)$ and $(t+1)G'(P)$ gives $0\le G'(s)-G'(s')\le G'(s)/(t+1)$, whence $0\le s-s'=O_0(s/t)$. Substituting $p_t(u)$ into the minimum for $H_{t+1}(u)$ and $p_{t+1}(u)$ into the minimum for $H_t(u)$ gives the sandwich in~\eqref{eq:Delta}, with $0\le G(s)-G(s')\le G'(s)(s-s')=O_0(s^2/t)$. Expanding $-\frac12\ln(1+1/t)=-\frac{1}{2t}+O_0(t^{-2})$ and $-\varepsilon M((t+1)^{-1/2}-t^{-1/2})=\frac{\varepsilon M}{2t^{3/2}}+O_M(t^{-5/2})$ completes the proof.
\end{proof}

\begin{lemma}[Horizontal Match and Tangent-Error Bootstrap]\label{lem:horiz}
There exists $t_1(M)\ge 1$ (independent of $u$) such that for all $t\ge t_1(M)$, all $u\in\R$ with $p=p_t(u)\ge -3/2$, and each $\sigma\in\{+1,-1\}$, putting $x:=X_{t+1}^\varepsilon(u)$ and $y:=Y_{t+1}^\varepsilon(u)$:
\begin{enumerate}[label=(\roman*),leftmargin=2em]
  \item There is a unique $w=w_\sigma\in(-3,3)$ solving $X_t^\varepsilon(u+w)=e^{\sigma a}x$, and $h_t^\varepsilon(e^{\sigma a}x)=Y_t^\varepsilon(u+w)$.
  \item Setting $E_\sigma:=H_t(u)+pw-H_t(u+w)$, we have $0\le E_\sigma<9/(2tm_0)$ and
  \begin{equation}\label{eq:exact_match}
    w = \frac{\sigma a+\Delta/2+E_\sigma/2}{c}, \qquad
    \ln\frac{e^{\sigma a} h_t^\varepsilon(e^{\sigma a}x)}{y} = \frac{\sigma ap-\Delta-E_\sigma}{c}.
  \end{equation}
  \item Uniformly over all $u$ with $p_t(u)\ge -3/2$ and all $t\ge t_1(M)$,
  \begin{equation}\label{eq:E_asymp}
    E_\sigma = \frac{1}{2t} + O_0(s/t) + O_M(t^{-2}).
  \end{equation}
\end{enumerate}
\end{lemma}

\begin{proof}
Note $c\in[\frac14,2]$ and $a+\frac12\max G\le a+\frac13 a^2<0.39<\frac12$. Choose $t_1(M)$ so that for all $t\ge t_1(M)$: (a) $\frac{3}{tm_0}<\frac16$ and (b) $|\sigma a+\Delta/2|<\frac12$ for all $u\in\R,\sigma=\pm 1$.

(i) Since $p_t(u)\ge -3/2$ and condition~(a) gives $\frac{3}{tm_0}<\frac16$, we have $p_t(v)\ge p_t(u)-\frac{3}{tm_0}>-\frac53>-2$ for all $v\in[u-3,u+3]$. In particular, in the inner regime we have $u+3<u_{*,t}$ (since $p_t\equiv -2$ on $[u_{*,t},\infty)$), and in both regimes $(\ln X_t^\varepsilon)'(v)=1+\frac12 p_t(v)>\frac16>0$ on $[u-3,u+3]$. Thus $\ln X_t^\varepsilon$ increases by more than $\frac12$ on both $[u-3,u]$ and $[u,u+3]$, giving a unique $w\in(-3,3)$ (with $u+w<u_{*,t}$ in the inner regime), and Lemma~\ref{lem:geom}(i)--(ii) yields $h_t^\varepsilon(e^{\sigma a}x)=Y_t^\varepsilon(u+w)$.

(ii) Concavity and $1/(tm_0)$-Lipschitzness of $H_t'=p_t$ yield $0\le E_\sigma\le w^2/(2tm_0)<9/(2tm_0)=O_0(t^{-1})$. Substituting $H_t(u+w)=H_t(u)+pw-E_\sigma$ into $\ln X_t^\varepsilon(u+w)-\ln X_t^\varepsilon(u)=\sigma a+\Delta/2$ and $\sigma a+\ln Y_t^\varepsilon(u+w)-\ln y$ gives~\eqref{eq:exact_match}.

(iii) Since $\Delta+E_\sigma=G(s)+O_M(t^{-1})=O_0(s)+O_M(t^{-1})$ and $|\frac1c-1|\le 2s$,~\eqref{eq:exact_match} gives $w=\sigma a+O_0(s)+O_M(t^{-1})$. Since $|w|<3$, $|w^2-a^2|\le (3+a)|w-\sigma a|=O_0(s)+O_M(t^{-1})$.
\begin{itemize}[leftmargin=2em]
  \item If $s\le 1/4$, condition~(a) gives $|p_t(v)|<s+\frac16<\frac12\le P$ on $[u-3,u+3]$, so $H_t$ is $C^2$ there with $-H_t''(v)=(t g''(p_t(v)))^{-1}=(1+O_0(s+t^{-1}))/(ta^2)$. Integrating twice gives $E_\sigma = \frac{w^2}{2ta^2}(1+O_0(s+t^{-1})) = \frac{1}{2t}+O_0(s/t)+O_M(t^{-2})$.
  \item If $s>1/4$, $0\le E_\sigma<9/(2tm_0)$ and $1/t<4s/t$ give $|E_\sigma-\frac{1}{2t}|\le 4(\frac{9}{2m_0}+\frac12)\frac{s}{t}=O_0(s/t)$. \qedhere
\end{itemize}
\end{proof}

\begin{proposition}[Barrier Comparison and Prior Bounds]\label{prop:barrier}
There exist a common constant $M>0$ and an integer $t_0\ge 1$ such that for all $t\ge t_0$ and all $x>0$:
\begin{equation}\label{eq:barriers}
  h_{t+1}^-(x) \;\le\; (\cA h_t^-)(x), \qquad h_{t+1}^+(x) \;\ge\; (\cA h_t^+)(x).
\end{equation}
Consequently, writing $b_t^\pm(u):=\exp(H_t^\pm(u))$, there exist constants $c_-,c_+,b,B,c_*>0$ such that for all $t\ge t_0$ and all $u\in\R$,
\begin{equation}\label{eq:prior_sandwich}
  c_- b_t^-(u) \;\le\; f_t(u) \;\le\; c_+ b_t^+(u), \qquad
  b e^{-3u^2/(2a^2 t)} \;\le\; \sqrt{t}\,f_t(u) \;\le\; B e^{-c_*\min(u^2/t,\,|u|)}.
\end{equation}
In particular, $d_t=\Theta(2^{t/2}t^{-1/4})$, $h_t=\frac12\ln t+O(1)$, and for every fixed $r\ge 1$,
\begin{equation}\label{eq:prior_moments}
  \E|\Theta_t|^r = O_r(t^{r/2}), \qquad \E\bigl|H_t(\Theta_t)+\tfrac{1}{2}\ln t\bigr|^r = O_r(1).
\end{equation}
\end{proposition}

\begin{proof}
For $p=p_t(u)\ge -3/2$ and $t\ge t_1(M)$, let $(x,y)=(X_{t+1}^\varepsilon(u),Y_{t+1}^\varepsilon(u))$. Averaging $\sigma=\pm 1$ in~\eqref{eq:exact_match} and using that $\Phi(A,B):=\ln(\frac12(e^A+e^B))$ is $1$-Lipschitz in the $\ell_\infty$ norm,~\eqref{eq:Delta} and~\eqref{eq:E_asymp} cancel $\frac{1}{2t}$ and yield
\[
  c\ln\frac{(\cA h_t^\varepsilon)(x)}{y} = K(c,s)-G(s)-\frac{\varepsilon M}{2t^{3/2}} + R(t,u),
  \qquad |R(t,u)| \le C_1\frac{s}{t} + C_2(M)t^{-2},
\]
where $K(c,s):=c\ln\cosh(as/c)$ and $C_1$ (taken as the maximum over both regimes) is strictly independent of $M,t,u$. Since $\partial_c K=\ln\cosh z-z\tanh z\le 0$ ($z=as/c$) and $\frac{z^2}{2}-\frac{z^4}{12}\le\ln\cosh z\le\frac{z^2}{2}$:
\begin{itemize}[leftmargin=2em]
  \item \emph{Inner ($\varepsilon=-1$, $p\ge -3/2$, $0\le s\le 2$):} With $b:=1+s/2\ge c$, $a^2<\frac18$, and $1+s\le 3$,
  \[
    K(c,s)-G_-(s) \;\ge\; \frac{a^2 s^2}{2b}\left(\frac{s}{2(1+s)}-\frac{a^2 s^2}{6b^2}\right) \;\ge\; \frac{a^2}{32}s^3.
  \]
  \item \emph{Outer ($\varepsilon=+1$, $0\le s\le 1/2$):} Since $(1-s/2)(1+\frac23 s)=1+\frac{s}{6}(1-2s)\ge 1$, $\frac1c\le 1+\frac23 s$ gives $K(c,s)-G_+(s)\le\frac{a^2 s^2}{2}(1+\frac23 s - 1 - s) = -\frac{a^2}{6}s^3$.
\end{itemize}
Put $\kappa:=a^2/32$ and $C_3:=\frac23 C_1\sqrt{2C_1/(3\kappa)}$ (independent of $M$), so $C_1 s/t \le \frac\kappa 2 s^3 + C_3 t^{-3/2}$. Fix $M:=2C_3+1$. Taking $t_0\ge\max\{t_1^\pm(M),\lceil(2C_2^\pm(M)+1)^2\rceil\}$ yields $(\cA h_t^-)(x)>y$ and $(\cA h_t^+)(x)<y$ for all $p\ge -3/2$. This completes the outer barrier globally by Lemma~\ref{lem:geom}(i).

For the inner barrier when $p<-3/2$ and $u\le u_{*,t+1}$, let $(x,y)=(X_{t+1}^-(u),Y_{t+1}^-(u))$ and $v:=u-2a$. Then $H_t^-(v)-H_t^-(u)\ge -2ap-\frac{2a^2}{tm_0}>3a-\frac{54}{t}$, while~\eqref{eq:Delta} and $B_{t+1}^--B_t^-<0$ give $\Delta\le G_-(2)=\frac23 a^2$. Increasing $t_0$ if needed so $54/t_0\le a-\frac23 a^2$, we have $H_t^-(v)-H_t^-(u)\ge\Delta+2a$, which yields $X_t^-(v)\ge e^{-a}x$ and $Y_t^-(v)\ge e^{3a}y$. Hence $h_t^-(e^{-a}x)\ge Y_t^-(v)\ge e^{3a}y$, and dropping the $\sigma=+1$ term in~\eqref{eq:A_def} gives $(\cA h_t^-)(x)\ge\frac12 e^{2a}y=y$. By Lemma~\ref{lem:geom}(ii), $u\in(-\infty,u_{*,t+1}]$ exhausts $(0,X_{\max,t+1}]$ (with $p_t(u_{*,t+1})=-2<-3/2$), while $h_{t+1}^-=0$ outside $(0,X_{\max,t+1}]$. This proves~\eqref{eq:barriers}.

At $t=t_0$, $\phi_{t_0}$ is bounded above, has bounded support, and is bounded below by a positive constant on $(0,2^{-(t_0-1)/2}]$, while $h_{t_0}^-$ has bounded support and height and $\Omega_{t_0}^+$ contains $(0,e^{B_{t_0}^+/2}]^2$. Choosing $C_{\mathrm{in}}>0$ small and $C_{\mathrm{out}}>0$ large gives $S_{C_{\mathrm{in}}}h_{t_0}^-\le\phi_{t_0}\le S_{C_{\mathrm{out}}}h_{t_0}^+$. By Lemma~\ref{lem:T_props}, Lemma~\ref{lem:geom}(iii), and~\eqref{eq:barriers}, induction gives $S_{C_{\mathrm{in}}}h_t^-\le\phi_t\le S_{C_{\mathrm{out}}}h_t^+$ for all $t\ge t_0$, which in polar-log densities is $c_- b_t^-\le f_t\le c_+ b_t^+$ with $c_-=C_{\mathrm{in}}^2$ and $c_+=C_{\mathrm{out}}^2$.

For the explicit tail bounds in~\eqref{eq:prior_sandwich}: on $[-2,2]$, $g_-(p)\ge \frac{a^2}{6}p^2$, so $J_t^-(u)\ge\min_{p\in\R}(pu+\frac{ta^2}{6}p^2)=-\frac{3u^2}{2a^2 t}$; on $[-\frac12,\frac12]$, $g_+(p)\le\frac{3a^2}{4}p^2$, and testing $p=-\sgn(u)\min(\frac{2|u|}{3a^2 t},\frac12)$ gives $J_t^+(u)\le -c_*\min(u^2/t,|u|)$ with $c_*=\min(\frac{1}{3a^2},\frac14)=\frac14$. Evaluating at $u=a$ in~\eqref{eq:exact_durfee} gives $d_t=\Theta(2^{t/2}t^{-1/4})$, and integrating~\eqref{eq:prior_sandwich} yields~\eqref{eq:prior_moments} and $h_t=\frac12\ln t+O(1)$.
\end{proof}

\section{Proof of Theorem~\texorpdfstring{\ref{thm:exact}}{1.1}: Global Gaussian local limit theorem}\label{sec:exact_proof}

We now upgrade the two-sided order bounds of Proposition~\ref{prop:barrier} to global uniform convergence~\eqref{eq:unif_clt} and the exact constant~\eqref{eq:exact_const}. Throughout this section, we use the log-abscissa recursion~\eqref{eq:Wt_rec} and the notation of Theorem~\ref{thm:polar}(iv): at step $t\ge 0$, $A=W_t(\cdot+a)$, $B=W_t^\top(\cdot-a)$, $C=W_{t+1}=\frac12(A+B)$, $q=(A-B)/(2C)$, with corresponding polar-log densities $R(u)=f_t(u+a)$, $S(u)=f_t(a-u)=R(-u)$, and $F(u)=f_{t+1}(u)$.

\subsection{Step 1. Symmetry and comparison with a random walk}

By Theorem~\ref{thm:polar}(i), (iv) and Cauchy--Schwarz,
\begin{equation}\label{eq:L1_sym}
  \|F-R\|_1 = \|F-S\|_1 = \int C|q|\,dX \le \sqrt{2\delta_t},
  \qquad
  \|F - F(-\cdot)\|_1 \le 2\sqrt{2\delta_t}.
\end{equation}
Define $(Pf)(u)=\frac12[f(u+a)+f(a-u)]$. Then $Pf_t=\frac12(R+S)$. Put $Q(X)=X-\frac12\ln C(X)$ where $C(X)>0$ and $Q(X)=0$ elsewhere.

\begin{lemma}[Layer-Cake Lipschitz Estimates]\label{lem:lip_est}
For every Lipschitz function $\psi:\R\to\R$ and every $t\ge 0$,
\begin{equation}\label{eq:lip_two}
\begin{aligned}
  \left|\int_{\R}\psi(u)\bigl(F(u)-(Pf_t)(u)\bigr)\,du\right| &\;\le\; \tfrac{1}{2}\Lip(\psi)\,\delta_t, \\
  \left|\int_{\R}\psi(u)\frac{R(u)-S(u)}{2}\,du - \int_{\R} C q\,\psi(Q)\,dX\right| &\;\le\; \tfrac{1}{2}\Lip(\psi)\,\delta_t.
\end{aligned}
\end{equation}
\end{lemma}

\begin{proof}
First assume $\psi$ is bounded. By~\eqref{eq:layer_cake},
\begin{align*}
  \int \psi(R-F)\,du &= \int_{\R}\int_C^A \psi\bigl(X-\tfrac{1}{2}\ln\lambda\bigr)\,d\lambda\,dX \\
  &= \int Cq\,\psi(Q)\,dX + \int_{\R}\int_C^A \bigl[\psi(X-\tfrac{1}{2}\ln\lambda)-\psi(Q(X))\bigr]\,d\lambda\,dX.
\end{align*}
The integrand in the error term is bounded by $\frac12\Lip(\psi)|\ln(\lambda/C)|$, and for every $v\ge 0$ and $C>0$,
\[
  \int_{\min(C,v)}^{\max(C,v)} |\ln(\lambda/C)|\,d\lambda = v\ln(v/C) - v + C.
\]
Repeat the calculation for $B$. The terms in $Cq\,\psi(Q)$ cancel in the average and survive in the half-difference. In both cases the integrated error is at most $\tfrac12\Lip(\psi)\delta_t$ by~\eqref{eq:entropy_inc}. This proves~\eqref{eq:lip_two} for bounded tests. For an unbounded test, truncate at $\pm K$ and use dominated convergence. Indeed, $\int C|Q|<\infty$ follows from the finite first moment of $C$ and $\int C|\ln C|<\infty$.
\end{proof}

\begin{lemma}[Weak CLT and Second-Moment Asymptotics]\label{lem:weak_clt}
As $t\to\infty$, $\Theta_t/\sqrt{t}\Rightarrow\mathcal{N}(0,a^2)$, and
\begin{equation}\label{eq:second_mom_asymp}
  \E[\Theta_t^2] = a^2 t + O\bigl(t^{3/4}\ln(t+1)\bigr), \qquad
  \int_{\R} X^2 C(X)\,dX = a^2 t + O\bigl(t^{3/4}\ln(t+1)\bigr).
\end{equation}
\end{lemma}

\begin{proof}
The dual $(P^*\psi)(v)=\frac12[\psi(v-a)+\psi(a-v)]$ preserves the class of $1$-Lipschitz functions, so $P$ is non-expansive in $1$-Wasserstein distance $W_1$. By~\eqref{eq:lip_two} and telescoping,
\[
  W_1(f_t, P^t f_0) \;\le\; \sum_{k=0}^{t-1} W_1(f_{k+1}, Pf_k) \;\le\; \tfrac{1}{2}\sum_{k=0}^{t-1}\delta_k = \tfrac{1}{2}(h_t-h_0) = O(\ln(t+1)).
\]
Since $\phi_0(x)=2^{-1/2}\one_{(0,\sqrt{2}]}(x)$, we have $f_0(u)=e^{-2|u-a|}$ and $(Pf_0)(u)=e^{-2|u|}$ (even, variance $\frac12$). On even densities, $P$ acts as a simple symmetric random walk step $\pm a$, so $Z_t\sim P^t f_0$ has variance $(t-1)a^2+\frac12$, fourth moment $O(t^2)$, and $Z_t/\sqrt{t}\Rightarrow\mathcal{N}(0,a^2)$. Since $W_1(\Theta_t/\sqrt{t},Z_t/\sqrt{t})=O(\ln(t+1)/\sqrt{t})\to 0$, we obtain $\Theta_t/\sqrt{t}\Rightarrow\mathcal{N}(0,a^2)$.

Testing with $\psi(u)=\min(u^2,t^{3/2})$ (which has $\Lip(\psi)=2t^{3/4}$) gives $|\E\psi(\Theta_t)-\E\psi(Z_t)|\le 2t^{3/4}W_1(f_t,P^t f_0)=O(t^{3/4}\ln(t+1))$, while the tail error on each side is bounded by $\E[\cdot^4]/t^{3/2}=O(t^{1/2})$ using~\eqref{eq:prior_moments}. This yields the first estimate in~\eqref{eq:second_mom_asymp}. Since $C=W_{t+1}$ is the law of $\Theta_{t+1}+\frac12 H_{t+1}(\Theta_{t+1})-E$ with $E\sim\Exp(2)$, expanding the square via~\eqref{eq:prior_moments} and Cauchy--Schwarz adds at most $O(\sqrt{t}\ln(t+1)+\ln^2(t+1))$, giving the second estimate.
\end{proof}

\subsection{Step 2. A summable entropy residual and good times}

\begin{lemma}[Summable Entropy Residual]\label{lem:fisher}
For $t\ge 1$, define $D_t^\circ := \int_{\R} C(X)\bigl(q(X) + \frac{X}{at}\bigr)^2\,dX \ge 0$. Then
\begin{equation}\label{eq:D_summable}
  \sum_{t=1}^\infty D_t^\circ < \infty, \qquad \delta_t \longrightarrow 0, \qquad \|\phi_t-\phi_t^\top\|_{L^1}\longrightarrow 0.
\end{equation}
Moreover, for every sufficiently large $N$, there exists an integer $n=n(N)\le N$ such that $n/N\to 1$ and $n(D_{n-1}^\circ+D_n^\circ)\to 0$ as $N\to\infty$ (we call any such sequence a \emph{good-time sequence}; along it, $\delta_{n-1}+\delta_n=O(1/n)$).
\end{lemma}

\begin{proof}
Since $Cq=\frac12(A-B)$ with $A=W_t(\cdot+a)$ and $B=W_t^\top(\cdot-a)$, substituting $Y=X\pm a$ and using $A_t-B_t=2\Theta_t$ and~\eqref{eq:entropy_drift} yields for all $t\ge 1$:
\[
  \int X C q\,dX = \tfrac{1}{2}\bigl((\E[A_t]-a) - (\E[B_t]+a)\bigr) = \E[\Theta_t]-a = \tfrac{1}{2}\delta_{t-1} - a.
\]
Expanding $D_t^\circ$, bounding $\int Cq^2\le 2\delta_t$ by Theorem~\ref{thm:polar}(iv), and substituting~\eqref{eq:second_mom_asymp} gives
\[
  0 \;\le\; D_t^\circ \;\le\; 2\delta_t - \frac{1}{t} + \frac{\delta_{t-1}}{at} + O\bigl(t^{-5/4}\ln(t+1)\bigr).
\]
Write $\mathcal H_N=\sum_{t=1}^N1/t$. The first two terms sum to $2h_{N+1}-2h_1-\mathcal H_N=O(1)$. Summation by parts gives
\[
 \sum_{t=1}^N\frac{\delta_{t-1}}t
 =\frac{h_N}N-h_0+\sum_{t=1}^{N-1}\frac{h_t}{t(t+1)}=O(1).
\]
The error is summable. Hence $\sum_{t\ge1}D_t^\circ<\infty$. Moreover,
\[
  \delta_t \;\le\; \int Cq^2\,dX \;\le\; 2D_t^\circ + \frac{2}{a^2 t^2}\int X^2 C\,dX = 2D_t^\circ + O(1/t) \longrightarrow 0,
\]
and~\eqref{eq:L1_sym} with Theorem~\ref{thm:polar}(i) gives $\|\phi_t-\phi_t^\top\|_1=\|f_t-f_t(-\cdot)\|_1\to 0$. Finally, setting $r_N:=\sum_{j\ge\lfloor N/2\rfloor-1}D_j^\circ\to 0$ and $L_N:=\lceil N(\sqrt{r_N}+N^{-1/2})\rceil$, choosing $n\in\{N-L_N+1,\dots,N\}$ minimizing $D_{n-1}^\circ+D_n^\circ$ yields $D_{n-1}^\circ+D_n^\circ\le 2r_N/L_N\le 2\sqrt{r_N}/N=o(1/n)$ and $n/N\to 1$.
\end{proof}

\subsection{Step 3. Hellinger bounds and compactness in position and phase}

\begin{lemma}[Hellinger Comparison]\label{lem:hellinger}
For any two functions $\phi_1,\phi_2\in\mathcal{C}$, letting $f_i=f_{\phi_i}$ and $W_i=W_{\phi_i}$,
\begin{equation}\label{eq:hellinger}
  \int_{\R}\bigl(\sqrt{f_1(u)}-\sqrt{f_2(u)}\bigr)^2\,du \;\le\; \int_{\R}\frac{(W_1(X)-W_2(X))^2}{W_1(X)+W_2(X)}\,dX
\end{equation}
(interpreting the integrand on the right as $0$ where $W_1+W_2=0$).
\end{lemma}

\begin{proof}
Fix $u\in\R$ and suppose $r=f_1(u)>s=f_2(u)>0$. For any $\lambda\in(s,r)$, put $X:=u+\frac12\ln\lambda$. Since $(e^u\sqrt{r},e^{-u}\sqrt{r})\in\Omega_{\phi_1}$ and $e^X=e^u\sqrt{\lambda}<e^u\sqrt{r}$, monotonicity of $\phi_1$ gives $\phi_1(e^X)\ge e^{-u}\sqrt{r}$, hence $W_1(X)=e^X\phi_1(e^X)\ge\sqrt{\lambda r}$. Conversely, $e^X>e^u\sqrt{s}$ implies $\phi_2(e^X)\le e^{-u}\sqrt{s}$ (otherwise downward-leftward closure would place $(e^u\sqrt{s+\varepsilon},e^{-u}\sqrt{s+\varepsilon})\in\Omega_{\phi_2}$, contradicting $f_2(u)=s$), hence $W_2(X)\le\sqrt{\lambda s}$. Because $(a,b)\mapsto(a-b)/(a+b)$ is increasing in $a$ and decreasing in $b$ for $a>b\ge 0$,
\[
  \frac{W_1(X)-W_2(X)}{W_1(X)+W_2(X)} \;\ge\; \frac{\sqrt{\lambda r}-\sqrt{\lambda s}}{\sqrt{\lambda r}+\sqrt{\lambda s}} = \frac{\sqrt{r}-\sqrt{s}}{\sqrt{r}+\sqrt{s}}.
\]
Integrate in $\lambda$ from $s$ to $r$. The right side becomes $(\sqrt r-\sqrt s)^2$. Interchanging the indices covers $s>r$. Now integrate in $u$. At fixed $\lambda$, the translation $X=u+\frac12\ln\lambda$ carries the symmetric difference of the two superlevel sets to the corresponding difference for $W_1,W_2$ by~\eqref{eq:level_set}. Tonelli's theorem allows us to integrate first in $\lambda$ at fixed $X$. The integrand is then $|W_1-W_2|/(W_1+W_2)$ on an interval of length $|W_1-W_2|$. This proves~\eqref{eq:hellinger}.
\end{proof}

Set $\ell:=2a=\ln 2$ and $v_n(u):=\sqrt{n}\,f_n(u)$. Along any good-time sequence $n$, Lemma~\ref{lem:hellinger} applied at $t=n-1$ to $(C,A)$ and $(C,B)$ (noting $\frac{(C-A)^2}{C+A}=\frac{C q^2}{2+q}\le Cq^2$ since $q\in[-1,1]$) gives $\|\sqrt{f_n}-\sqrt{f_n(-\cdot)}\|_2\le 2\sqrt{2\delta_{n-1}}=O(n^{-1/2})$. Applied at $t=n$ to $(A,B)$ (where $\frac{(A-B)^2}{A+B}=2Cq^2$) it gives $\|\sqrt{f_n(\cdot+a)}-\sqrt{f_n(a-\cdot)}\|_2\le\sqrt{4\delta_n}=O(n^{-1/2})$, i.e., reflection across $a$ has $L^2$ error $O(n^{-1/2})$. Composing reflection across $0$ and reflection across $a$ shifts $u$ to $u+2a=u+\ell$, so
\[
  \int_{\R}\bigl|\sqrt{f_n(u+\ell)}-\sqrt{f_n(u)}\bigr|^2\,du = O(n^{-1}).
\]
Since $v_n\le B$ uniformly by~\eqref{eq:prior_sandwich}, multiplying by $(\sqrt{f_n(u+\ell)}+\sqrt{f_n(u)})^2\le 4B/\sqrt{n}$ yields
\begin{equation}\label{eq:shift_L2}
  \int_{\R}|v_n(u+\ell)-v_n(u)|^2\,du = O(n^{-1/2}).
\end{equation}

Separate macroscopic coordinate $z$ and lattice phase $\theta\in[0,\ell]$ by setting $z_j:=j\ell/\sqrt{n}$, $V_n(z_j,\theta):=v_n(j\ell+\theta)$, and interpolating linearly in $z$ between $z_j$ and $z_{j+1}$. By~\eqref{eq:shift_L2},
\[
  \int_{\R}\int_0^\ell |\partial_z V_n(z,\theta)|^2\,d\theta\,dz
  = \frac{\sqrt{n}}{\ell}\int_{\R}|v_n(u+\ell)-v_n(u)|^2\,du = O(1),
\]
whence $\|V_n(z,\cdot)-V_n(z',\cdot)\|_{L^2(0,\ell)}\le C|z-z'|^{1/2}$ by Cauchy--Schwarz. By~\eqref{eq:2lip}, $|v_n'|\le 2v_n\le 2B=:L$ a.e., so each slice $\theta\mapsto V_n(z,\theta)$ is $L$-Lipschitz uniformly in $n$ and $z$. If two $L$-Lipschitz functions on $[0,\ell]$ differ by $\eta$ at a point, they differ by at least $\eta/2$ on a subinterval of length at least $\min(\ell,\eta/(4L))$, so $\|V_n(z,\cdot)-V_n(z',\cdot)\|_\infty = O(|z-z'|^{1/3})$. Thus $\{V_n\}$ is uniformly bounded and equicontinuous on $\R\times[0,\ell]$. By Arzel\`a--Ascoli and diagonalization, every subsequence has a further subsequence converging uniformly on compact subsets of $\R\times[0,\ell]$ to a continuous limit $V(z,\theta)$ satisfying $V(z,\ell)=V(z,0)$ (since $V_n(z_j,\ell)=V_n(z_j+\ell/\sqrt{n},0)$). For every continuous $\Psi:\R\times(\R/\ell\Z)\to\R$ compactly supported in $z$, Riemann-sum approximation yields along the convergent subsequence
\begin{equation}\label{eq:phase_limit}
  \int_{\R} f_n(u)\Psi(u/\sqrt{n},u)\,du \longrightarrow \int_{\R}\frac{1}{\ell}\int_0^\ell V(z,\theta)\Psi(z,\theta)\,d\theta\,dz.
\end{equation}
Take $\Psi(z,\theta)=b(z)$ in~\eqref{eq:phase_limit}. Lemma~\ref{lem:weak_clt} and continuity give
\[
  \frac1\ell\int_0^\ell V(z,\theta)\,d\theta=G_*(z)
  \qquad (z\in\R).
\]

\subsection{Step 4. Elimination of the phase dependence}

\begin{lemma}[Phase Independence and Good-Time Uniform Convergence]\label{lem:kill_phase}
Along any good-time sequence $n\to\infty$,
\begin{equation}\label{eq:good_unif}
  \sup_{u\in\R}\bigl|\sqrt{n}\,f_n(u) - G_*(u/\sqrt{n})\bigr| \longrightarrow 0.
\end{equation}
\end{lemma}

\begin{proof}
Set $t=n-1$, so $F=f_n$ and $C=W_n$. Let $K>0$ be fixed and let $\psi=\psi_n\in C_c^1([-K\sqrt{n},K\sqrt{n}])$ have $\|\psi\|_\infty+\|\psi'\|_\infty$ uniformly bounded in $n$. Suppose first that $\psi$ is even. Since $R-S$ is odd, $\int\psi(R-S)=0$, so the second bound in~\eqref{eq:lip_two} yields $|\int Cq\,\psi(Q)\,dX|=O(1/n)$. By Lemma~\ref{lem:fisher} and~\eqref{eq:D_summable}, $n D_{n-1}^\circ\to 0$, so replacing $q$ by $-X/(a(n-1))$ incurs error at most $\|\psi\|_\infty\sqrt{D_{n-1}^\circ}=o(n^{-1/2})$. Multiplying by $a(n-1)/\sqrt{n}$ gives
\begin{equation}\label{eq:XpsiC}
  \int_{\R}\frac{X}{\sqrt{n}}\,\psi(Q(X))\,C(X)\,dX = o(1).
\end{equation}

We now change variables from $X$ to $u$ on the exact staircase $\phi_n$. On each horizontal segment $y=Y_j$ of $\partial\Omega_{\phi_n}$, we have $X=u+\frac12 H_n(u)$, $C(X)=e^X Y_j=f_n(u)$, $Q(X)=X-\frac12\ln(e^X Y_j)=u$, and $H_n'(u)=+2$, so $dX=(1+\frac12 H_n'(u))\,du$ and $C(X)\,dX=(f_n(u)+\frac12 f_n'(u))\,du$. On each vertical segment $x=X_j$, $X$ is constant (measure zero in $dX$) and $H_n'(u)=-2$, so $f_n(u)+\frac12 f_n'(u)\equiv 0$. Hence~\eqref{eq:XpsiC} holds identically as
\[
  \int_{\R}\frac{u+\frac12 H_n(u)}{\sqrt{n}}\,\psi(u)\bigl(f_n(u)+\tfrac{1}{2}f_n'(u)\bigr)\,du = o(1).
\]
Using $|f_n'|\le 2f_n$ and~\eqref{eq:prior_moments}, the $H_n(u)$ contribution is $O(\ln n/\sqrt{n})=o(1)$. Since $u\psi(u)$ is odd and supported in $[-K\sqrt{n},K\sqrt{n}]$,~\eqref{eq:L1_sym} bounds the $u f_n(u)$ contribution by $\frac12 K\|\psi\|_\infty\|f_n-f_n(-\cdot)\|_1=O_K(n^{-1/2})=o(1)$. What remains is
\begin{equation}\label{eq:ufprime}
  \int_{\R}\frac{u}{\sqrt{n}}\,\psi(u)\,f_n'(u)\,du = o(1).
\end{equation}
If instead $\psi$ is odd, then $g(u):=\frac{u}{\sqrt{n}}\psi(u)\in C_c^1([-K\sqrt{n},K\sqrt{n}])$ is even with $g'(u)$ odd and uniformly bounded by $O_K(1)$; integrating by parts and applying~\eqref{eq:L1_sym} gives $|\int g f_n'|=|\int g' f_n|=O_K(n^{-1/2})=o(1)$. By even-odd decomposition,~\eqref{eq:ufprime} holds for every such $\psi_n$.

Now choose $\psi_n(u):=b(u/\sqrt{n})\chi(u)$ with arbitrary $b\in C_c^1(\R)$ and $\chi\in C^1(\R/\ell\Z)$. Integrating~\eqref{eq:ufprime} by parts leaves all terms except the $\chi'$ term of order $O(n^{-1/2})$. Passing to any convergent subsequence $V_{n_k}\to V$ via~\eqref{eq:phase_limit} yields
\[
  \int_{\R} z b(z)\frac{1}{\ell}\int_0^\ell V(z,\theta)\chi'(\theta)\,d\theta\,dz = 0.
\]
By continuity, $\int_0^\ell V(z,\theta)\chi'(\theta)\,d\theta=0$ for every $z\neq 0$ and every $\chi\in C^1(\R/\ell\Z)$. Since every continuous zero-mean $\ell$-periodic function is the derivative of some $\chi\in C^1(\R/\ell\Z)$, $V(z,\cdot)$ is constant for every $z\neq 0$, and hence for $z=0$ by continuity. Matching the phase average forces $V(z,\theta)\equiv G_*(z)$. Because every subsequence has the same limit $G_*$, the whole sequence $V_n\to G_*$ converges uniformly on compact sets. Using $|u/\sqrt{n}-z_j|\le\ell/\sqrt{n}$ and the uniform tail decay in~\eqref{eq:prior_sandwich} establishes~\eqref{eq:good_unif}.
\end{proof}

\subsection{Step 5. From good times to all large times}

\begin{proof}[Proof of Theorem~\ref{thm:exact}]
Recall the barrier densities $b_s^\pm(u)=\exp(B_s^\pm+J_s^\pm(u))$ from Proposition~\ref{prop:barrier}. Whenever $s/n\to\rho>0$, we have uniformly on compact $z$-sets:
\begin{equation}\label{eq:bar_limit}
  \sqrt{n}\,b_s^\pm(\sqrt{n}\,z) \longrightarrow \rho^{-1/2}\exp\!\left(-\frac{z^2}{2a^2\rho}\right).
\end{equation}
Indeed, $\sqrt{n}\,e^{B_s^\pm}\to\rho^{-1/2}$, and since $g_\pm(p)=\frac12 a^2 p^2+O(|p|^3)$ and $g_\pm''\ge m_0>0$, the minimizer at $u=\sqrt{n}\,z$ is $O(n^{-1/2})$ uniformly on $|z|\le R$, so substituting both the quadratic minimizer $-\sqrt{n}\,z/(a^2 s)$ and the true minimizer yields $J_s^\pm(\sqrt{n}\,z)=-nz^2/(2a^2 s)+O(n^{-1/2})\to -z^2/(2a^2\rho)$.

Fix $\eta\in(0,\frac12)$, set $\rho_\pm:=1\pm\eta$, $s_\pm:=\lfloor\rho_\pm n\rfloor$, and $A_\pm:=C_*\sqrt{\rho_\pm}(1\pm\eta)$. We claim that along any good-time sequence $n$, for all sufficiently large $n$ and all $u\in\R$,
\begin{equation}\label{eq:tight_sandwich}
  A_- b_{s_-}^-(u) \;\le\; f_n(u) \;\le\; A_+ b_{s_+}^+(u).
\end{equation}
On $|u|\le R\sqrt{n}$ (for any fixed $R>0$), by~\eqref{eq:good_unif} and~\eqref{eq:bar_limit} the rescaled lower barrier converges uniformly to $C_*(1-\eta)e^{-z^2/(2a^2(1-\eta))}\le(1-\eta)G_*(z)<G_*(z)$ and the upper barrier converges to $C_*(1+\eta)e^{-z^2/(2a^2(1+\eta))}\ge(1+\eta)G_*(z)>G_*(z)$, both with strict positive margin on $|z|\le R$. For the tails $|u|\ge R\sqrt{n}$, observe that for $s'>s>0$ and $u>0$,
\[
  \frac{d}{du}\ln\frac{b_{s'}^\pm(u)}{b_s^\pm(u)} = p_{s'}^\pm(u) - p_s^\pm(u) \;\ge\; 0,
\]
since $p_s^\pm(u)\le0$ and its magnitude is nonincreasing in $s$ by Lemma~\ref{lem:regularity}. Thus the ratio is nondecreasing in $|u|$. At $|u|=R\sqrt n$, consider the ratios
\[
  \frac{A_- b_{s_-}^-}{c_- b_n^-}
  \quad\text{and}\quad
  \frac{A_+ b_{s_+}^+}{c_+ b_n^+}.
\]
By~\eqref{eq:bar_limit}, their limits as $n\to\infty$ tend to zero and infinity, respectively, as $R\to\infty$. Fix $R$ so that the first limit is below one and the second exceeds one. Monotonicity and~\eqref{eq:prior_sandwich} now give~\eqref{eq:tight_sandwich} throughout the tails for all sufficiently large good times.

Now let $N\to\infty$ be arbitrary and pick $n=n(N)\le N$ from Lemma~\ref{lem:fisher}. Since multiplying the polar-log density by $A$ corresponds to isotropic scaling $S_{\sqrt{A}}$,~\eqref{eq:tight_sandwich} reads $S_{\sqrt{A_-}}h_{s_-}^-\le\phi_n\le S_{\sqrt{A_+}}h_{s_+}^+$. For large $N$ we have $s_\pm\ge t_0$, so applying $\cT^{N-n}$ via Lemma~\ref{lem:T_props} and Proposition~\ref{prop:barrier} gives
\[
  A_- b_{s_-+N-n}^-(u) \;\le\; f_N(u) \;\le\; A_+ b_{s_++N-n}^+(u) \qquad (\forall u\in\R).
\]
Because $(s_\pm+N-n)/N\to\rho_\pm=1\pm\eta$,~\eqref{eq:bar_limit} sandwiches $\sqrt{N}\,f_N(\sqrt{N}\,z)$ on every compact set $|z|\le K$ between $C_*(1-\eta)e^{-z^2/(2a^2(1-\eta))}+o(1)$ and $C_*(1+\eta)e^{-z^2/(2a^2(1+\eta))}+o(1)$. Letting $\eta\downarrow 0$ gives uniform convergence on compact sets, and the uniform tail bound in~\eqref{eq:prior_sandwich} upgrades this to global uniform convergence~\eqref{eq:unif_clt}. Evaluating~\eqref{eq:unif_clt} at $z=a/\sqrt{t}\to 0$ and invoking~\eqref{eq:exact_durfee} proves~\eqref{eq:exact_const}.

For the inverse problem,~\eqref{eq:exact_const} implies
\[
 B(d_t)=t+o(1),\qquad d_{t+1}/d_t\to\sqrt2.
\]
For large $t$ put $\varepsilon_t=\max_{j\in\{t-1,t\}}|B(d_j)-j|$. On the interval $d_{t-1}<n\le d_t$, monotonicity of $B$ gives
\[
 -\varepsilon_t\le T(n)-B(n)<1+\varepsilon_t.
\]
The capacities are eventually strictly increasing. Since $B(d_t+1)-B(d_t)=o(1)$, the choices $n=d_t$ and $n=d_t+1$ give the two limits in~\eqref{eq:Tn_exact}. For the ceiling formula, project $B(n)$ onto $[t-1+1/t,t]$. The displacement is at most $\varepsilon_t+1/t$ and the projected value has ceiling $t$.

Finally, put $g_t(z)=\sqrt t\, f_t(\sqrt t\,z)$. For large $t$,~\eqref{eq:prior_sandwich} gives
\[
 |\ln g_t(z)|\le C(1+z^2),\qquad
 g_t(z)\le B\exp(-c_*\min\{z^2,|z|\}).
\]
Dominated convergence applied to $|z|^r g_t(z)$ for $r>0$ and to $g_t\ln g_t$ proves the moment and entropy assertions.
\end{proof}

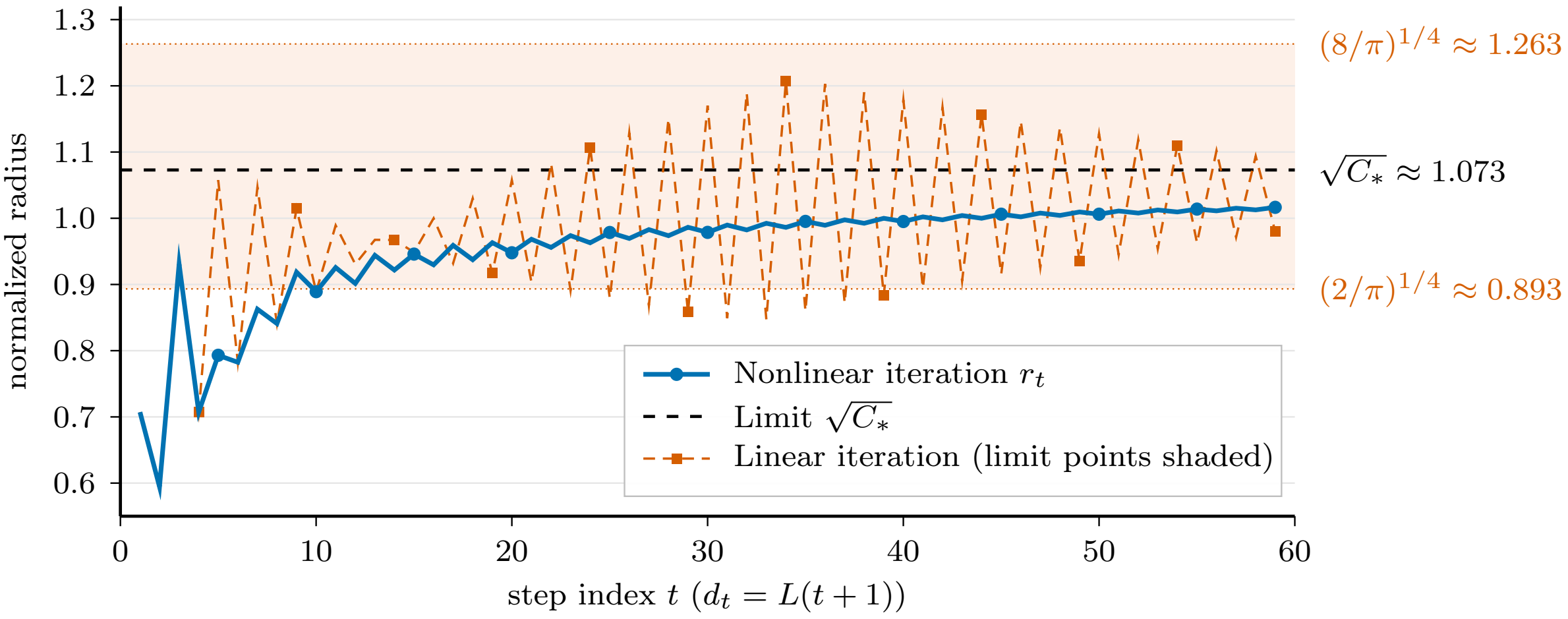
\begin{figure}[t!]
\centering
\resizebox{\linewidth}{!}{%
\begin{tikzpicture}[>=stealth, font=\footnotesize]
  \definecolor{oiBlue}{HTML}{0072B2}
  \definecolor{oiVerm}{HTML}{D55E00}
  \definecolor{oiBand}{HTML}{FCE4D6}
  \definecolor{oiGray}{HTML}{555555}

  \fill[oiBand, fill opacity=0.55] (0, 2.051) rectangle (10.6, 4.261);
  \draw[oiVerm, thin, densely dotted] (0, 2.051) -- (10.6, 2.051);
  \draw[oiVerm, thin, densely dotted] (0, 4.261) -- (10.6, 4.261);

  \foreach \yv in {0.6, 0.7, 0.8, 0.9, 1.0, 1.1, 1.2, 1.3} {
    \draw[black!10, thin] (0, {(\yv-0.55)/0.77*4.6}) -- (10.6, {(\yv-0.55)/0.77*4.6});
  }

  \draw[thick] (0,0) -- (10.6,0);
  \draw[thick] (0,0) -- (0,4.6);
  \foreach \tv in {0, 10, 20, 30, 40, 50, 60} {
    \draw ({\tv/60.0*10.6}, 0) -- ({\tv/60.0*10.6}, -0.09) node[below, font=\scriptsize] {$\tv$};
  }
  \foreach \yv in {0.6, 0.7, 0.8, 0.9, 1.0, 1.1, 1.2, 1.3} {
    \draw (0, {(\yv-0.55)/0.77*4.6}) -- (-0.09, {(\yv-0.55)/0.77*4.6}) node[left, font=\scriptsize] {$\yv$};
  }
  \node[below, font=\scriptsize] at (5.3, -0.45) {step index $t$ ($d_t = L(t+1)$)};
  \node[rotate=90, above, font=\scriptsize] at (-0.72, 2.3) {normalized radius};

  \draw[black, thick, dashed] (0, 3.124) -- (10.6, 3.124);
  \node[anchor=west, font=\scriptsize] at (10.68, 3.124) {$\sqrt{C_*} \approx 1.073$};
  \node[anchor=west, font=\scriptsize, oiVerm] at (10.68, 4.261) {$(8/\pi)^{1/4} \approx 1.263$};
  \node[anchor=west, font=\scriptsize, oiVerm] at (10.68, 2.051) {$(2/\pi)^{1/4} \approx 0.893$};

  \draw[oiVerm, semithick, densely dashed] (0.177,0.939) -- (0.353,0.266) -- (0.530,2.274) -- (0.707,0.939) -- (0.883,3.031) -- (1.060,1.389) -- (1.237,2.968) -- (1.413,1.738) -- (1.590,2.777) -- (1.767,2.026) -- (1.943,2.624) -- (2.120,2.274) -- (2.297,2.494) -- (2.473,2.492) -- (2.650,2.382) -- (2.827,2.688) -- (3.003,2.282) -- (3.180,2.867) -- (3.357,2.193) -- (3.533,3.031) -- (3.710,2.111) -- (3.887,3.183) -- (4.063,2.037) -- (4.240,3.326) -- (4.417,1.967) -- (4.593,3.459) -- (4.770,1.903) -- (4.947,3.585) -- (5.123,1.843) -- (5.300,3.705) -- (5.477,1.787) -- (5.653,3.819) -- (5.830,1.777) -- (6.007,3.927) -- (6.183,1.852) -- (6.360,3.900) -- (6.537,1.924) -- (6.713,3.825) -- (6.890,1.993) -- (7.067,3.755) -- (7.243,2.059) -- (7.420,3.688) -- (7.597,2.123) -- (7.773,3.624) -- (7.950,2.185) -- (8.127,3.564) -- (8.303,2.245) -- (8.480,3.506) -- (8.657,2.302) -- (8.833,3.450) -- (9.010,2.359) -- (9.187,3.397) -- (9.363,2.413) -- (9.540,3.346) -- (9.717,2.466) -- (9.893,3.297) -- (10.070,2.518) -- (10.247,3.249) -- (10.423,2.568);
  \fill[oiVerm] (0.662,0.894) rectangle (0.752,0.984);
    \fill[oiVerm] (1.545,2.732) rectangle (1.635,2.822);
    \fill[oiVerm] (2.428,2.447) rectangle (2.518,2.537);
    \fill[oiVerm] (3.312,2.148) rectangle (3.402,2.238);
    \fill[oiVerm] (4.195,3.281) rectangle (4.285,3.371);
    \fill[oiVerm] (5.078,1.798) rectangle (5.168,1.888);
    \fill[oiVerm] (5.962,3.882) rectangle (6.052,3.972);
    \fill[oiVerm] (6.845,1.948) rectangle (6.935,2.038);
    \fill[oiVerm] (7.728,3.579) rectangle (7.818,3.669);
    \fill[oiVerm] (8.612,2.257) rectangle (8.702,2.347);
    \fill[oiVerm] (9.495,3.301) rectangle (9.585,3.391);
    \fill[oiVerm] (10.378,2.523) rectangle (10.468,2.613);
  \draw[oiBlue, very thick] (0.177,0.939) -- (0.353,0.266) -- (0.530,2.274) -- (0.707,0.939) -- (0.883,1.452) -- (1.060,1.389) -- (1.237,1.868) -- (1.413,1.738) -- (1.590,2.202) -- (1.767,2.026) -- (1.943,2.244) -- (2.120,2.100) -- (2.297,2.354) -- (2.473,2.221) -- (2.650,2.365) -- (2.827,2.268) -- (3.003,2.444) -- (3.180,2.314) -- (3.357,2.468) -- (3.533,2.377) -- (3.710,2.499) -- (3.887,2.425) -- (4.063,2.532) -- (4.240,2.467) -- (4.417,2.560) -- (4.593,2.506) -- (4.770,2.586) -- (4.947,2.531) -- (5.123,2.607) -- (5.300,2.561) -- (5.477,2.627) -- (5.653,2.583) -- (5.830,2.643) -- (6.007,2.606) -- (6.183,2.660) -- (6.360,2.625) -- (6.537,2.674) -- (6.713,2.643) -- (6.890,2.688) -- (7.067,2.659) -- (7.243,2.701) -- (7.420,2.674) -- (7.597,2.713) -- (7.773,2.688) -- (7.950,2.725) -- (8.127,2.701) -- (8.303,2.735) -- (8.480,2.714) -- (8.657,2.745) -- (8.833,2.725) -- (9.010,2.754) -- (9.187,2.735) -- (9.363,2.763) -- (9.540,2.745) -- (9.717,2.771) -- (9.893,2.755) -- (10.070,2.779) -- (10.247,2.764) -- (10.423,2.787);
  \fill[oiBlue] (0.883,1.452) circle (1.7pt);
    \fill[oiBlue] (1.767,2.026) circle (1.7pt);
    \fill[oiBlue] (2.650,2.365) circle (1.7pt);
    \fill[oiBlue] (3.533,2.377) circle (1.7pt);
    \fill[oiBlue] (4.417,2.560) circle (1.7pt);
    \fill[oiBlue] (5.300,2.561) circle (1.7pt);
    \fill[oiBlue] (6.183,2.660) circle (1.7pt);
    \fill[oiBlue] (7.067,2.659) circle (1.7pt);
    \fill[oiBlue] (7.950,2.725) circle (1.7pt);
    \fill[oiBlue] (8.833,2.725) circle (1.7pt);
    \fill[oiBlue] (9.717,2.771) circle (1.7pt);
    \fill[oiBlue] (10.423,2.787) circle (1.7pt);

  \fill[white, fill opacity=0.95] (4.55, 0.18) rectangle (10.48, 1.54);
  \draw[black!25, thin] (4.55, 0.18) rectangle (10.48, 1.54);
  \draw[oiBlue, very thick] (4.72, 1.28) -- (5.32, 1.28);
  \fill[oiBlue] (5.02, 1.28) circle (1.7pt);
  \node[anchor=west, font=\scriptsize] at (5.40, 1.28) {Nonlinear iteration $r_t$};
  \draw[black, thick, dashed] (4.72, 0.90) -- (5.32, 0.90);
  \node[anchor=west, font=\scriptsize] at (5.40, 0.90) {Limit $\sqrt{C_*}$};
  \draw[oiVerm, semithick, densely dashed] (4.72, 0.52) -- (5.32, 0.52);
  \fill[oiVerm] (4.975, 0.475) rectangle (5.065, 0.565);
  \node[anchor=west, font=\scriptsize] at (5.40, 0.52) {Linear iteration (limit points shaded)};
\end{tikzpicture}%
}
\caption{Normalized radii for $1\le t\le59$. The solid curve shows $r_t=t^{1/4}2^{-t/2}d_t$ with $d_t=L(t+1)$ from Taylor's table~\cite{Taylor2018}. The black line marks the limit $\sqrt{C_*}$ in Theorem~\ref{thm:exact}. The dashed vermilion curve shows $t^{1/4}2^{-t/2}\tilde d_t$. The shaded interval is its set of subsequential limits (Remark~\ref{rem:obstruction}).}
\label{fig:constant_convergence}
\end{figure}

\begin{remark}[The linear iteration]\label{rem:obstruction}
Let $\tilde\phi_t=\cA^{t-1}\phi_1$ and define $\tilde d_t=2^{t/2}\sqrt{f_{\tilde\phi_t}(a)}$. Put $m=t-1$, $p_k=2^{-m}\binom mk$, $X_k=(m-2k)a$, $b_k=e^{X_k-a}$ and $q_k=\sum_{j=0}^k2^{j-k}p_j$. Expanding the binomial gives
\[
  \tilde\phi_t(x)=\sum_{j=0}^m p_j e^{-X_j}\one_{\{x\le e^{X_j}\}},
  \qquad e^{X_k}\tilde\phi_t(e^{X_k})=q_k .
\]
The hypograph is the union of the rectangles with upper right corners $(e^{X_k},q_ke^{-X_k})$. Intersecting each rectangle with the ray $u=a$ gives
\[
  2^{-t/2}\tilde d_t=\max_{0\le k\le m}\min\{b_k,q_k/b_k\}.
\]
This formula also covers intersections on vertical segments.

Write $Q_t=2\sqrt{2/(\pi t)}$ and $\xi_t=(m-1)/2-\tfrac12\log_2 Q_t$. By Stirling's formula, $q_k\le2\max_j p_j=Q_t(1+o(1))$ uniformly in $k$. For $k$ nearest to $\xi_t$, we have $k=m/2+O(\ln t)$. Uniformly for $0\le h\le\lfloor\ln t\rfloor$, Stirling's formula gives $p_{k-h}\sim Q_t/2$. Summing with weights $2^{-h}$ gives $q_k\sim Q_t$ at this index. Since $b_k=\sqrt{Q_t}\,2^{\xi_t-k}$, the uniform upper bound and the lower bound at a nearest integer give
\[
 t^{1/4}2^{-t/2}\tilde d_t
 =(8/\pi)^{1/4}2^{-\operatorname{dist}(\xi_t,\Z)}(1+o(1)).
\]
For even $t$, $\xi_t$ is congruent to $-7/4+\tfrac14\log_2(\pi t)$ modulo one. This expression increases without bound in steps tending to zero, so it approaches every phase modulo one along a subsequence. The set of subsequential limits is therefore $[(2/\pi)^{1/4},(8/\pi)^{1/4}]$. See Figure~\ref{fig:constant_convergence}.
\end{remark}

\section{Explicit bounds for all times}\label{sec:explicit}

The proof of Theorem~\ref{thm:explicit} is completely self-contained and uses neither Theorem~\ref{thm:exact} nor computer verification.

\subsection{An upper bound from energy decay}

For $t\ge 0$, set $S_t:=\sup_{u\in\R} f_t(u)$ and $E_t:=\int_{\R} f_t(u)^2\,du$. By Theorem~\ref{thm:polar}(i), $S_t=\operatorname*{ess\,sup} W_t$ and $E_t=\int W_t^2\,dX$. From $C=\frac12(A+B)$, we have $S_{t+1}\le S_t$, $S_0=1$, $E_t\le S_t$, and
\[
  \Delta_t := E_t - E_{t+1} = \int\Bigl[\tfrac{1}{2}(A^2+B^2) - \tfrac{1}{4}(A+B)^2\Bigr]\,dX = \frac{1}{4}\int(A-B)^2\,dX \ge 0.
\]

\begin{lemma}[$L^2$ Layer-Cake Inequality]\label{lem:L2_layer}
For any $\phi_1,\phi_2\in\mathcal{C}$, $\int_{\R}(f_{\phi_1}-f_{\phi_2})^2\,du \le 2\int_{\R}(W_{\phi_1}-W_{\phi_2})^2\,dX$.
\end{lemma}

\begin{proof}
Fix $u\in\R$ and suppose $r=f_{\phi_1}(u)\ge s=f_{\phi_2}(u)$. As in Lemma~\ref{lem:hellinger}, for every $\lambda\in(s,r)$ and $X=u+\frac12\ln\lambda$, we have $W_{\phi_1}(X)-W_{\phi_2}(X)\ge\sqrt{\lambda}(\sqrt{r}-\sqrt{s})$. Integrating over $\lambda\in(s,r)$ gives
\[
  \int_s^r \bigl(W_{\phi_1}(u+\tfrac12\ln\lambda)-W_{\phi_2}(u+\tfrac12\ln\lambda)\bigr)\,d\lambda
  \;\ge\; \frac{2}{3}(\sqrt{r}-\sqrt{s})(r^{3/2}-s^{3/2}) \;\ge\; \frac{(r-s)^2}{2},
\]
where the difference between the last two expressions is $(\sqrt r-\sqrt s)^4/6$. Interchanging the indices covers $s>r$. Integration as in Lemma~\ref{lem:hellinger} gives the claim.
\end{proof}

Applying Lemma~\ref{lem:L2_layer} to $(R,S)$ gives $\|f_t-f_t(2a-\cdot)\|_2^2\le 8\Delta_t$, and to $(F,R)$ and $(F,S)$ (since $\|C-A\|_2^2=\|C-B\|_2^2=\Delta_t$) gives $\|f_{t+1}-f_{t+1}(-\cdot)\|_2^2\le 8\Delta_t$. Composing the two reflections yields, for every $t\ge 1$ and $\ell=2a=\ln 2$,
\[
  J_t := \int_{\R}|f_t(u+\ell)-f_t(u)|^2\,du \;\le\; 16(\Delta_{t-1}+\Delta_t) = 16(E_{t-1}-E_{t+1}).
\]
Fix a phase $\theta\in[0,\ell]$, write $b_j:=f_t(j\ell+\theta)$ ($j\in\Z$), and $M(\theta):=\max_j b_j$. Since $b_j\to 0$ as $|j|\to\infty$, the total variation of $b_j^{3/2}$ is at least $2M(\theta)^{3/2}$. By concavity of $\sqrt{\cdot}$, $|x^{3/2}-y^{3/2}|=\frac32|\int_y^x\sqrt{u}\,du|\le\frac32|x-y|\sqrt{(x+y)/2}$. Integrating over $\theta\in[0,\ell]$ and applying Cauchy--Schwarz with $\int f_t=1$ gives
\[
  2\int_0^\ell M(\theta)^{3/2}\,d\theta \;\le\; \frac{3}{2}\sqrt{J_t}
  \;\implies\; \int_0^\ell M(\theta)^{3/2}\,d\theta \;\le\; \frac{3}{4}\sqrt{J_t} \;\le\; 3\sqrt{E_{t-1}-E_{t+1}}.
\]
Let $u_0$ attain $S_t=f_t(u_0)$. On $[u_0-\ell/2,u_0+\ell/2]$,~\eqref{eq:2lip} gives $f_t(u)\ge S_t e^{-2|u-u_0|}$, so
\[
  \int_0^\ell M(\theta)^{3/2}\,d\theta \;\ge\; \int_{u_0-\ell/2}^{u_0+\ell/2} S_t^{3/2} e^{-3|u-u_0|}\,du = \frac{2}{3}\bigl(1-2^{-3/2}\bigr)S_t^{3/2}.
\]
Combining the two inequalities and squaring gives
\[
  E_{t-1}-E_{t+1} \;\ge\; \kappa S_t^3, \qquad \kappa := \frac{4}{81}\bigl(1-2^{-3/2}\bigr)^2 > 0.0206.
\]

We now establish the explicit peak bound $S_t\le 16/\sqrt{t}$ for all $t\ge 1$ by strong induction. For $1\le t\le 256$ this is trivial since $S_t\le S_0=1\le 16/\sqrt{t}$. For $t\ge 257$, let $m:=\lceil t/3\rceil\in[86,t-1]$ and sum $E_{k-1}-E_{k+1}\ge\kappa S_k^3$ over $k=m+1,\dots,t$:
\[
  \kappa(t-m)S_t^3 \;\le\; E_m + E_{m+1} \;\le\; 2E_m \;\le\; 2S_m \;\le\; \frac{32}{\sqrt{m}}.
\]
Hence
\[
  t^{3/2}S_t^3\le
  \frac{32}{\kappa(1-m/t)\sqrt{m/t}}
  \le \frac{32\sqrt3}{\kappa(2/3-1/257)}<16^3.
\]
This closes the induction. By~\eqref{eq:exact_durfee}, $d_t\le 2^{t/2}\sqrt{S_t}\le4\cdot2^{t/2}t^{-1/4}$.

\subsection{An explicit inner barrier and its binomial calibration}

Consider the inner barrier $h_t^-$ with $g_-(p)=\frac{a^2 p^2}{2(1+|p|)}$, $P=2$, and $B_t^-=-\frac12\ln t + 56/\sqrt{t}$ for $t\ge N:=16384$. We use $0.346<a<0.347$ and $0.12<a^2<0.121$. By~\eqref{eq:Delta} and convexity of $x^{-1/2}$,
\[
  -\frac{1}{t} \;\le\; B_{t+1}^- - B_t^- \;\le\; \Delta \;\le\; G_-(s) + B_{t+1}^- - B_t^-,
  \qquad
  B_{t+1}^- - B_t^- \;\le\; -\frac{1}{2t} + \frac{1}{4t^2} - \frac{28}{(t+1)^{3/2}}.
\]
If $p<-3/2$, the right-end proof of Proposition~\ref{prop:barrier} only requires $54/t<a-\frac23 a^2$, which holds comfortably for $t\ge N$ ($54/N<0.0033<0.266$).

For $p\ge -3/2$, we have $\frac{3}{tm_0}=\frac{81}{ta^2}<0.042$ and $a+|\Delta|/2<\frac12$, so both branches $|w_\sigma|<3$ exist and satisfy
\[
  |w_\sigma| \;\le\; \frac{a+G_-(s)/2+1/(2t)}{c-0.021}, \qquad
  E_\sigma \;\le\; \frac{w_\sigma^2(1+s+0.042)^3}{2ta^2}.
\]
By~\eqref{eq:exact_match}, a sufficient condition for $h_{t+1}^-(x)\le(\cA h_t^-)(x)$ is
\begin{equation}\label{eq:explicit_A}
  K(c,s) - G_-(s) \;\ge\; (B_{t+1}^--B_t^-) + \max_\sigma E_\sigma.
\end{equation}
\begin{itemize}[leftmargin=2em]
  \item \emph{Case $s\ge1/4$.} The numerator in the bound for $|w_\sigma|$ is at most $1.12a$. Table~\ref{tab:explicit_cases} gives bounds on each subinterval $[l,h]$. For column three use $1.12^2(1+1.042/l)^3/[2(c_{\min}-0.021)^2]$. For column four set $b(s)=1+s/2$ in the first three rows and $b(s)=1$ in the last. Since $c\le b(s)$, the bounds on $\ln\cosh$ give
  \[
    \frac{K(c,s)-G_-(s)}{s^3}
    \ge \frac{0.12}{2b(h)}
      \left(\frac{\gamma}{1+h}-\frac{0.121h}{6b(l)^2}\right),
  \]
  where $\gamma=1/2$ in the first three rows and $\gamma=1$ in the last. In every row $N$ times column four exceeds column three. Since $B_{t+1}^-<B_t^-$, this proves~\eqref{eq:explicit_A}.
  \item \emph{Case $0\le s\le1/4$.} The preceding lower bound with $l=0$, $h=1/4$ and $\gamma=1/2$ gives $K-G_-\ge0.020s^3$ by continuity. The bounds above give $|w_\sigma|<0.41$ and $|p_t|\le0.292$ on the segment. Thus the local Lipschitz constant is at most $1.292^3/(ta^2)<19/t$ and $|p_t-p|\le8/t$. Put $x=s+8/t\le0.251$. Then
  \[
    |w_\sigma|/a\le(1+0.19x)/(1-x/2)\le1+x,\qquad
    2tE_\sigma\le(1+x)^5\le1+9x.
  \]
  With $y=s\sqrt t$, it suffices that
  \[
    4.5y-0.020y^3+36.25/\sqrt t\le28(1+1/t)^{-3/2}.
  \]
  The cubic has maximum $3\sqrt{75}$ for $y\ge0$, and the inequality holds even with this maximum at $t=N$.
\end{itemize}
Hence $h_{t+1}^-\le\cA h_t^-$ globally for all $t\ge N=16384$.

\begin{table}[t!]
\centering
\caption{Algebraic bounds verifying~\eqref{eq:explicit_A} across the four subintervals of $s\ge 1/4$ for $t\ge N=16384$ and $M=56$.}
\label{tab:explicit_cases}
\begin{tabular}{lccc}
\toprule
Range & $c_{\min}$ & Upper bound on $t\max_\sigma E_\sigma/s^3$ & Lower bound on $(K-G_-)/s^3$ \\
\midrule
$\frac14\le s\le\frac12$ & $0.75$ & $164$ & $0.015$ \\
$\frac12\le s\le 1$ & $0.50$ & $81$ & $0.009$ \\
$1\le s\le 2,\; p>0$ & $1.50$ & $3$ & $0.00375$ \\
$1\le s\le \frac32,\; p<0$ & $0.25$ & $103$ & $0.022$ \\
\bottomrule
\end{tabular}
\end{table}

Next we calibrate $h_N^-$ inside $\phi_N$ via constant-weight binary strings. For any integers $m+n=t$, $1\le k\le m$, and $0\le k-1\le n$, we have
\begin{equation}\label{eq:binom_cap}
  M_t\!\left(\binom{n}{k-1}\right) \;\ge\; \binom{m}{k}.
\end{equation}
Give the active side all length-$m$ words of weight $k$ and the other side all length-$n$ words of weight $k-1$. Order the candidates lexicographically with $1$ first on the low side and last on the high side. At each step a voltage cut reads the next bit of the active word, with $1$ denoting a flip. The flips alternate. When the first side makes its $k$th flip, the other side has made exactly $k-1$ flips. Any unread bits of either word are then zeros. Thus $m+n$ queries suffice, including when $k=1$.

Set $N=4K=16384$. The two tails of the inner boundary lie on the horizontal and vertical segments through the endpoints described in Lemma~\ref{lem:geom}(ii). Thus it suffices to check the scaled boundary for $|u|\le u_{*,N}=\tfrac49a^2 N$. Put $y=|u|/(2a)$, $q=\lfloor u/(2a)\rfloor$ and $j=|q|$. Then
\[
 y\le \frac{\ln2}{9}N<1261.9,\qquad
 j\le\lfloor y\rfloor+1\le1262<0.31K.
\]
Take $m=2K-q$, $n=2K+q$ and $k=K$ in~\eqref{eq:binom_cap}. Solving for $I(u)=B_N^--H_N^-(u)$ gives
\[
  \frac{I(u)}{2} = \frac{u^2}{a^2 N\bigl(1+\sqrt{1-2|u|/(a^2 N)}\bigr)^2} \;\ge\; \frac{y^2}{N-2y/a}.
\]
The sequence $\sqrt{4K}\binom{2K}{K}2^{-2K}$ is nondecreasing since the squared ratio of successive terms is $1+1/(4K(K+1))$ and exceeds $1.1$ at $K=6$. Relative to $2^{-2K}\binom{2K}{K}$, the normalized coefficients in rows $2K+j$ and $2K-j$ have factors
\[
 \prod_{i=1}^j\frac{2K+i}{2K+2i}
 \quad\text{and}\quad
 \prod_{i=0}^{j-1}\frac{2K-2i}{2K-i},
\]
respectively. Apply $\ln(1+x)\le x$ to the reciprocals. Since $j\le y+1$ and $0\le y<1262$, the two negative logarithms are bounded above by
\[
\begin{aligned}
 \frac{j(j+1)}N&\le\frac{y^2}N+\frac{3y+2}N<\frac{I(u)}2+\frac14,\\
 \frac{j(j-1)}{N-4j}&\le\frac{y^2}{N-4y}
 +\frac{Ny}{(N-4y)(N-4y-4)}<\frac{I(u)}2+\frac14.
\end{aligned}
\]
Here $2/a>4$, and each error term is less than $1/4$ even at $y=1262$. Also $\binom{n}{K-1}/\binom nK=K/(n-K+1)>3/4$. Since $e^u/2<2^q\le e^u$,
\[
 \frac{2^m}{2^{(N+1)/2}e^{-u}}=\frac{e^u}{\sqrt2\,2^q}\ge\frac1{\sqrt2},
 \qquad
 \frac{2^n}{2^{(N-1)/2}e^u}=\frac{\sqrt2\,2^q}{e^u}>\frac1{\sqrt2}.
\]
By~\eqref{eq:binom_cap} and~\eqref{eq:phi_def}, the rectangle with upper right corner $(\lambda X_N^-(u),\lambda Y_N^-(u))$ lies in $\Omega_{\phi_N}$ for
\[
  \lambda = \frac{1.1\cdot(3/4)}{\sqrt{2}\,N^{1/4}}\,e^{-1/4 - 28/\sqrt{N}} \;>\; \frac{1}{32}.
\]
Propagating $S_{1/32}h_N^-\le\phi_N$ for all $t\ge N$ and evaluating at $u=a$ (using $28/\sqrt{t}-3/(4t)>0$) yields $d_t\ge\frac{1}{32}\,2^{t/2}t^{-1/4}$ for all $t\ge N$.

For $1\le t<N$: for even $t=4h$ ($h\ge 1$), taking $m=n=2h, k=h$ in~\eqref{eq:binom_cap} gives $d_t\ge 2^{t/2}/(2\sqrt{t})$; for $t=4h+2$ ($h\ge 1$), taking $m=n=2h+1,k=h+1$ gives the same bound (and $t=2$ has $d_2=1>2/\sqrt{8}$); for odd $t\ge 3$, $d_t\ge d_{t-1}$ loses at most $\sqrt{2}$. Since $2\sqrt{2}\,N^{1/4}=32$, and $t=1$ satisfies $d_1=1\ge\frac{1}{32}\sqrt{2}$,~\eqref{eq:explicit_dt} holds for all $t\ge 1$.

For $n\ge2$, put $t=T(n)$ and $l=\log_2 n$. Then $d_{t-1}<n\le d_t$ and the leaf count gives $t\ge2l$. By~\eqref{eq:explicit_dt},
\[
 t\ge 2l-4+\tfrac12\log_2t\ge2l+\tfrac12\log_2l-\tfrac72,
 \qquad t<2l+11+\tfrac12\log_2(t-1).
\]
Put $t_*=2l+\frac12\log_2l+13$. Since $t_*-1<16l$, we have $t_*-\frac12\log_2(t_*-1)>2l+11$. The function $x-\frac12\log_2(x-1)$ is strictly increasing for $x\ge2$, so $t<t_*$. This proves~\eqref{eq:explicit_Tn}. \qed

\section{Interleaved thresholds and the area law}\label{sec:triangle}

\subsection{Oriented diagrams and exact costs}
For the candidate sets of Section~\ref{sec:intro}, order $U$ from largest to smallest and $D$ from smallest to largest. In the low state, row $i$ has length $h_i=\#\{d\in D:d<u_i\}$. After empty rows and columns are removed, the diagram consists of the cells
\[
  1\le i\le a,\qquad 1\le j\le h_i,\qquad h_1\ge\cdots\ge h_a>0.
\]
Here $a$ denotes the number of active ranks. We write $b=h_1$, $|h|=\sum_i h_i$, and $h^*$ for the transpose. In the high state use the transpose, so the active coordinate always comes first. Write $T(h)$ for the cost with this orientation.

In the increasing merge of the two sets, putting a rising candidate before an equal falling candidate implements the strict inequality $d<u$. Each query compares only the active threshold, so ties across the two sets do not obstruct any rank cut. Conversely, to realize a row of length $k$, place its rising candidate just after the $k$th falling candidate, using distinct positions in each gap. Thus the oriented row lengths determine all rank cuts and their subproblems. The counts in successive row prefixes recover the lengths by differencing.

On the common grid put $x=n+1-U$ and $y=D$. Then $x+y\le n$, and in either state the larger active ranks flip. Translating the lower endpoints to $1$ gives the three-parameter states
\[
  \cS(p,q,r)=\{(i,j)\in\Z^2:1\le i\le p,\ 1\le j\le q,\ i+j\le r\}.
\]
Cap $p,q$ at $r-1$ and treat $r<2$ or $\min(p,q)\le0$ as empty.

\begin{proposition}[Rank Cuts and Width Invariance]\label{prop:tri_rec}
Let $Q_t(h)$ and $B_t(p,q,r)$ indicate solvability in at most $t$ steps for $h$ and $\cS(p,q,r)$, respectively. Empty states are always solvable. At time zero exactly the states of area at most one are solvable. For $t\ge1$ and nonempty states,
\begin{equation}\label{eq:ferrers_dp}
 Q_t(h)\ \Longleftrightarrow\
 \bigvee_{k=0}^a\left[
 Q_{t-1}\bigl((h_1,\ldots,h_k)\bigr)\ \land\
 Q_{t-1}\bigl((h_{k+1},\ldots,h_a)^*\bigr)\right].
\end{equation}
In particular,
\begin{equation}\label{eq:tri_dp}
 B_t(p,q,r)=\bigvee_{k=0}^p\bigl(B_{t-1}(k,q,r)\land B_{t-1}(q,p-k,r-k)\bigr).
\end{equation}
Thus $T_\triangle(n)=\min\{t\ge0:B_t(n-1,n-1,n)=\mathrm{true}\}$ and $T(\lfloor n/2\rfloor)\le T_\triangle(n)\le T(n-1)$. For all finite candidate sets, the width and the pair have the same worst-case cost.
\end{proposition}

\begin{proof}
A cut keeps the first $k$ rows in the current state and transposes the remaining rows on the flip branch. Both subtrees must succeed. Conversely, the cut and any two such subtrees give a strategy. This proves~\eqref{eq:ferrers_dp}, including the paid forced flip at $k=0$ and the paid forced stay at $k=a$. Even a single row with two cells needs the former option. In the triangle, subtract $k$ from the active index on the flip branch before swapping axes. This gives~\eqref{eq:tri_dp}. The triangle contains a square of side $\lfloor n/2\rfloor$ and lies in a square of side $n-1$. Restriction of a rank strategy proves both inequalities.

Each query restricts one coordinate to an interval of ranks. Thus any nonempty leaf is $(U'\times D')\cap\{d<u\}$. The pair $(\max U',\min D')$ is feasible and uniquely maximizes $u-d$. A constant width therefore forces a singleton leaf, extending Corollary~\ref{cor:width_disjoint}.
\end{proof}

Solvability is monotone under restriction. In~\eqref{eq:ferrers_dp} one can find the largest solvable prefix by binary search and test just its transposed remainder. Two rank intervals and the active axis specify a node, giving $O(|U|^2|D|^2)$ nonempty states per budget level. For a rectangle put $R(p,q)=\min\{t:M_t(q)\ge p\}$. Counting leaves and restricting to rectangles gives
\[
 \max\bigl\{\lceil\log_2 |h|\rceil,\ \max_i R(i,h_i)\bigr\}
 \le T(h)\le R(a,b).
\]
For two sets of size $n$, the separated rectangle attains the maximum. A single feasible pair costs zero. If every candidate must occur, the smallest diagram by inclusion is the hook $(n,1,\ldots,1)$. For $n\ge2$ it costs exactly $1+R(1,n)$. A nonempty stay branch retains the first row, and a forced flip returns the same hook. Keeping just the first row attains the bound, since the flip branch is one row of length $n-1$. By~\eqref{eq:Mt_rec}, $R(1,n)=\min\{t:\Fib_{t+1}\ge n\}$.

\subsubsection*{Two finite examples}
For $U=\{3,5,6\}$ and $D=\{1,2,4\}$ the diagram is $(3,3,2)$ and the cost is five. Indeed, it is self-transpose, and keeping at least two rows costs at least $R(2,3)=4$ further steps. Keeping one leaves $(2,2,1)$ on the flip branch. This diagram cannot be solved in three steps. A forced flip leaves five cells for two steps, keeping two rows retains a $2\times2$ square, and keeping one leaves $(2,1)$, which costs three by~\eqref{eq:tri_dp}. The upper bound is $R(3,3)=5$. The common three-point grid gives $(2,1)$.

The diagrams $h=(4,3,2,2)$ and $h^*=(4,4,2,1)$ both have area $11$ and largest inscribed rectangle of area $8$. Yet $T(h)=5$ and $T(h^*)=6$. Both need at least five steps, since keeping any row retains a row of length four with $R(1,4)=4$, and a forced flip leaves all eleven cells. For $h$, keeping one row leaves $(3,3,1)$ on the flip branch. Keeping one row again leaves $(2,1,1)$, solvable in three steps by another one-row cut. For $h^*$, a five-step strategy could keep at most one row since $R(2,4)=5$. The one-row cut leaves $(3,2,1,1)$. Its largest prefix solvable in three steps is $(3)$, and the transposed remainder $(3,1)$ needs four steps. Indeed, both $(3,2)$ and $(3,1)$ retain a row costing three steps under any nonempty prefix cut. Their forced flips leave $(2,2,1)$ and $(2,1,1)$, respectively, neither solvable in two steps. Hence five steps fail for $h^*$, and an initial forced flip gives six.

\subsection{Area bounds at a fixed depth}

Let $P_t=\max_{j\ge1}jM_t(j)=2^t\sup f_t$. The last equality follows by maximizing the area of a rectangle in the diagram. Theorem~\ref{thm:exact} gives $P_t/d_t^2\to1$ and $d_{t-m}^2/d_t^2\to2^{-m}$ for fixed $m$.

Consider a rectangle with $a_1$ active and $a_2$ inactive candidates. The normalized upper right corner lies on the ray $u=\frac12\ln(2a_2/a_1)$. Solvability in $t$ queries is equivalent to $a_1a_2\le2^t f_t(u)$. If $a_1/a_2$ stays in a compact subinterval of $(0,\infty)$, then $u$ stays bounded and $2^t f_t(u)/d_t^2\to1$ uniformly by~\eqref{eq:unif_clt}. Hence, for fixed $\varepsilon>0$, all such rectangles of area at most $(1-\varepsilon)d_t^2$ are solvable for sufficiently large $t$.

\begin{lemma}[Necessary area bound]\label{lem:necessary_area}
If $h$ with projections of sizes $a,b$ is solvable in $t$ steps, then for every $0\le m\le t$,
\begin{equation}\label{eq:tree_area}
 |h|\le 2^m P_{t-m}+(a+b)\sqrt{P_{t-m}} .
\end{equation}
In particular, for solvable diagrams with $a,b=O(d_t)$ we have $\limsup |h|/d_t^2\le1$ as $t\to\infty$.
\end{lemma}

\begin{proof}
Truncate a solving tree at depth $m$, padding shorter branches with forced stays. Write $P=P_{t-m}$ and $z=\sqrt P$. Every rectangle inside a depth-$m$ leaf has area at most $P$ by restriction. In a nonempty leaf $E$ with minimal box $p\times q$, let $s_x$ be the number of rows shorter than $q$ and $s_y$ the number of columns shorter than $p$. We claim
\begin{equation}\label{eq:leaf_area}
 |E|\le P+z(s_x+s_y).
\end{equation}
If $q\le z$, the full rows form a rectangle of area at most $P$, and the remaining rows contribute at most $zs_x$. The case $p\le z$ follows by the same argument on columns. If $p,q>z$, every cell $(i,j)$ satisfies $ij\le P$ because it spans an inscribed rectangle. Representing cells by unit squares from the origin, we obtain a subset of the strips $x\le z$ or $y\le z$ inside the box. Their union has area $z(p+q)-P$. There are at most $P/q\le z$ full rows and at most $P/p\le z$ full columns. Hence $p+q\le s_x+s_y+2z$, proving~\eqref{eq:leaf_area}.

Return the axes of each leaf to their original order. Every incomplete row contains the last feasible cell of that original row. Indeed, the column interval is consecutive and contains both a feasible and an infeasible position in the row. Trimming empty columns preserves this property for any row still incomplete. Distinct leaves are disjoint, so each original row is charged at most once. The same holds for columns. Thus $\sum_E(s_x+s_y)\le a+b$. Summing~\eqref{eq:leaf_area} proves~\eqref{eq:tree_area}. After division by $d_t^2$, the first term tends to one for fixed $m$ and the second has limit superior $O(2^{-m/2})$. Now let $m\to\infty$.
\end{proof}

\begin{lemma}[Sufficient area bound]\label{lem:sufficient_area}
Fix $C>0$ and $0<\varepsilon<1$. For all sufficiently large $t$, every diagram with $a,b\le C d_t$ and $|h|\le(1-\varepsilon)d_t^2$ is solvable in $t$ steps.
\end{lemma}

\begin{proof}
Scale the unit cells by $1/d_t$ in both directions and use their upper right corners as the discrete points. The scaled diagram lies in $[0,C]^2$. We first cover all such diagrams by a fixed finite family of regions, then build a fixed finite tree for each region. Empty diagrams require no work.

\emph{Outer approximations.}
Choose a mesh $\delta>0$, put $N=\lceil C/\delta\rceil$ and $X=N\delta$, and extend the nonincreasing height function by zero to $X$. On each strip $((i-1)\delta,i\delta]$ take the supremum of the height and round up to a multiple $b_i$ of $\delta$. The excess area is at most $2X\delta$. Indeed, the successive height drops telescope to at most $C$, and rounding adds at most $\delta$ in height. At $0,\delta,\ldots,N\delta$ prescribe the values $b_1,b_1,b_2,\ldots,b_N$ and interpolate linearly. This majorizes the step function and adds at most $X\delta$ in area. Add $\gamma(X-x)$ for a fixed $\gamma>0$ to make the interpolant $f$ strictly decreasing. Choosing $\delta$ and then $\gamma$ small enough gives
\[
 K=\{(x,y):0\le x\le X,\ 0\le y\le f(x)\},\qquad
 \Area(K)\le 1-2\varepsilon/3,
\]
since the last addition costs $\gamma X^2/2$. Every discrete point lies in $K$. The possible lists $(b_1,\ldots,b_N)$ form a finite set, so the slopes of all these curves are bounded in absolute value by a fixed $L>0$.

\emph{Cuts with boundary weight.}
Give $K$ planar area measure plus $\eta\,dx$ on the graph of $f$, where $\eta>0$ satisfies $\eta X\le\varepsilon/3$. Its total mass is at most $1-\varepsilon/3$. No vertical or horizontal line has positive mass, by strict decrease. Bisect the mass along the active axis, changing axes on the flip branch. After $m$ levels every leaf has mass $w=2^{-m}\mu(K)$, where $\mu$ denotes this measure. Choose a common $m$ large enough that $2^{-m}\le 2\eta^2/L$.

Each closed leaf is the intersection of $K$ with a rectangle. Its minimal bounding box has positive side lengths $p,q$ since its mass is positive. Let $s$ be the length of the horizontal projection of the part of the graph in that box. If the graph cuts off a corner, it first meets the top edge and ends on the right edge, possibly at the lower right vertex. This follows from monotonicity and minimality of the box. At distance $v$ from the first contact the missing height is at most $Lv$. The missing area is thus at most $Ls^2/2$, also valid for a full box. The graph in the box contributes mass $\eta s$, since the box lies inside the cutting rectangle and cut lines have zero mass. Hence
\[
 pq\le w-\eta s+Ls^2/2\le w,\qquad s\le w/\eta\le2\eta/L .
\]

\emph{Return to ranks.}
Fix one such tree for each of the finitely many regions. Use its cuts on the scaled ranks, assigning points on each line consistently to one branch. This is a legal comparison even when a branch is forced. A discrete leaf lies in an abstract rectangle with sides $\lceil d_t p\rceil+1$ and $\lceil d_t q\rceil+1$, in the appropriate order. There are finitely many positive pairs $(p,q)$, so the aspect ratios stay in a compact subinterval of $(0,\infty)$. Uniformly over the leaves, the area is at most
\[
 (1-\varepsilon/3)2^{-m}d_t^2+O(d_t)
 \le (1-\varepsilon/4)d_{t-m}^2
\]
for large $t$. The rectangular estimate at the start of this subsection solves each leaf in $t-m$ further steps. Restricting to the actual candidates completes the strategy.
\end{proof}

\subsection{Inversion and the common grid}
\begin{proof}[Proof of Theorem~\ref{thm:triangle}]
Proposition~\ref{prop:tri_rec} proves the finite statements. Put $t=T(U_n,D_n)$ and suppose the projection sizes satisfy $a+b\le C\sqrt{A_n}$, with $A_n\to\infty$. The leaf count forces $t\to\infty$. Taking $m=0$ in~\eqref{eq:tree_area} gives
\[
 A_n\le P_t+C\sqrt{A_nP_t}.
\]
Thus $\sqrt{A_n/P_t}$ is bounded by the positive root of $x^2-Cx-1=0$. Since $P_t\sim d_t^2$ and $d_t/d_{t-1}\to\sqrt2$, the projections are $O(d_t)$ and $O(d_{t-1})$. Lemma~\ref{lem:necessary_area} now gives the upper bound below. Failure at time $t-1$ and Lemma~\ref{lem:sufficient_area}, for every fixed $\varepsilon>0$, give the lower bound:
\[
 (1-o(1))d_{t-1}^2\le A_n\le(1+o(1))d_t^2 .
\]
Using $B(d_t)=t+o(1)$ gives $t-1-o(1)\le B(\sqrt{A_n})\le t+o(1)$. Projecting onto $[t-1+1/t,t]$ changes this value by $o(1)$ and gives ceiling $t$. If $A_n\sim\rho n^2$ and both sizes are at most $n$, the projection condition holds and $B(\sqrt{A_n})=B(n)+\log_2\rho+o(1)$. This proves~\eqref{eq:area_law}. The shift applies before rounding.

For the common grid $A_n=n(n-1)/2$, so the shift is $-1$. To recover the capacity, put $n=N_t^\triangle$. Proposition~\ref{prop:tri_rec} gives $d_t+1\le n\le2d_t+1$. Lemma~\ref{lem:necessary_area} gives $\limsup N_t^\triangle/d_t\le\sqrt2$. For fixed $0<\beta<\sqrt2$, the grid of size $\lfloor\beta d_t\rfloor$ has area $(\beta^2/2+o(1))d_t^2$, so Lemma~\ref{lem:sufficient_area} makes it solvable. Letting $\beta\uparrow\sqrt2$ proves the capacity limit. Thus $B(N_t^\triangle)=t+1+o(1)$ and $N_{t+1}^\triangle/N_t^\triangle\to\sqrt2$. The grids are nested by restriction. Taking $n=N_t^\triangle$ and $n=N_t^\triangle+1$ as in the proof of~\eqref{eq:Tn_exact} proves both rounding limits in~\eqref{eq:tri_exact}.
\end{proof}

\section{Distinct parts and the 34-bit threshold}\label{sec:a064660}

\subsection{Proof of Theorem~\texorpdfstring{\ref{thm:a064660}}{1.4}}

\subsubsection*{Elementary bounds and the overlap identity}
The upper bound $D(k)\le 2L(k)$ is immediate: for any partition $\lambda$ with Durfee square $d=L(k)$, parts $\le d$ take at most $d$ distinct values, and since $\lambda_{d+1}\le d$ (treating absent rows as $0$), parts $>d$ occur only in rows $1,\dots,d$ (at most $d$ additional values). Combining with Theorem~\ref{thm:exact} gives the upper bound in~\eqref{eq:a064660_bounds}.

For the quadratic lower bound, let $S_t$ be the set of distinct parts of $\lambda^{(t+1)}$ and $V_t:=\{M_t(j):M_t(j)>0\}$ the set of distinct positive parts of $M_t=(\lambda^{(t+1)})^*$. Then $|S_t|=|V_t|=D(t+1)$, $S_{t+1}=S_t\cup V_t$, and $p\in S_t\iff M_t(p)>M_t(p+1)$.

First, $M_t(1)=\Fib_{t+2}$ and $M_t(2)=\Fib_{t+1}-1$ for all $t\ge 0$: the base cases $t=0,1$ hold directly, and inductively $M_t(j)\ge 2$ holds precisely for $1\le j\le\Fib_t$ ($t\ge 1$), since on that range both $M_{t-1}(j)$ and $M_{t-1}^*(j)$ are positive while outside it $M_{t-1}(j)=0$ and $M_{t-1}^*(j)\le 1$ (as $M_{t-1}(2)=\Fib_t-1$); hence $M_{t+1}(2)=M_t(2)+\Fib_t=\Fib_{t+2}-1$. In particular, for $t\ge 2$, $\lambda^{(t+1)}$ has a unique part strictly exceeding $\Fib_t$, namely $\Fib_{t+1}$.

Next, for $t\ge 2$ and $p\ge 3$, we have $M_t(p)\ge M_{t-1}(p)+M_{t-2}(p-1)$: for every $1\le j\le M_{t-2}(p-1)\le\Fib_{t-1}-1$, we have $M_{t-2}(j)\ge 1$ and $M_{t-2}^*(j)\ge p-1$, so $M_{t-1}(j)=M_{t-2}(j)+M_{t-2}^*(j)\ge p$, contributing at least $M_{t-2}(p-1)$ to $M_{t-1}^*(p)$. Put $Z_t(p):=\Fib_{t+1}-M_t(p)$ for $p\ge 2$. Then $Z_t(2)=1$, $Z_0(p)=Z_1(p)=1$, and $Z_t(p)\le Z_{t-1}(p)+Z_{t-2}(p-1)$ for $t\ge 2,p\ge 3$. By Pascal's identity and induction,
\[
  0 \;\le\; Z_t(p) \;\le\; \sum_{i=0}^{p-2}\binom{t-i}{i}
\]
(invalid binomial coefficients taken as $0$). For any $z\in(0,1)$, the weighted sum $P_t(z):=\sum_{i\le t/2}\binom{t-i}{i}z^i$ satisfies $P_t=P_{t-1}+zP_{t-2}$ with $P_0=P_1=1$, so induction via $\tau(z)^2=\tau(z)+z$ ($\tau(z):=(1+\sqrt{1+4z})/2>1$) gives $P_t(z)\le\tau(z)^t$ and hence $Z_t(p)\le z^{-(p-2)}\tau(z)^t$. Note $\tau(1)=\varphi$ and $\tau'(1)/\tau(1)=1/(\sqrt{5}\,\varphi)$. For any fixed $\theta\in(0,(\sqrt{5}\,\varphi)^{-1})$, choosing $z<1$ close enough to $1$ makes $\tau(z)z^{-\theta}<\varphi$, so $Z_t(p)=o(\Fib_{t-1})$ uniformly for $2\le p\le\lfloor\theta t\rfloor$. Hence for all sufficiently large $t$ and all $2\le p\le\lfloor\theta t\rfloor$,
\begin{equation}\label{eq:shell}
  \Fib_t \;<\; M_t(p) \;<\; \Fib_{t+1}.
\end{equation}
If such a $p$ belongs to $S_t$, then $M_t^*(M_t(p))=p$. By~\eqref{eq:shell}, $M_t(M_t(p))=1$. Hence $M_{t+1}(M_t(p))=p+1$, so $p+1\in V_{t+1}\subseteq S_{t+2}$.

Let $\rho_t$ be the largest integer with $\{1,\ldots,\rho_t\}\subseteq S_t$. Since $\rho_t\ge2$ for $t\ge2$ and $S_t\subseteq S_{t+2}$, we get $\rho_{t+2}\ge\min\{\rho_t,\lfloor\theta t\rfloor\}+1$ for large $t$. On either parity class the target increases by at most one per step. While below it, $\rho_t$ increases by at least one per step. Since $2\theta<1$, it eventually reaches the target and stays at or above it.

Thus $M_t(p)$ decreases strictly for $2\le p\le\lfloor\theta t\rfloor$. By~\eqref{eq:shell}, none of these values belongs to $S_t$. Therefore $D(t+2)-D(t+1)\ge\lfloor\theta t\rfloor-1$. Sum over $t$ and let $\theta\uparrow(\sqrt5\,\varphi)^{-1}$ to obtain the lower bound in~\eqref{eq:a064660_bounds}.

Finally, let $d=d_t$, $A_t:=d-|S_t\cap[1,d]|$, $B_t:=d-|V_t\cap[1,d]|$, and $e_t:=\one_{\{\lambda_d^{(t+1)}=d>\lambda_{d+1}^{(t+1)}\}}$. Counting distinct parts $\le d$ via $S_t$ and distinct parts $>d$ via row-block endpoints in $V_t\cap[1,d]$ (deducting the corner $(d,d)$ when $e_t=1$) yields the exact deficit identity $D(t+1)=2d-A_t-B_t-e_t$. Setting $C_t:=|S_t\cap V_t|$, the union $S_{t+1}=S_t\cup V_t$ gives $D(t+2)=2D(t+1)-C_t$. Iterating forward and using $2^{-J}D(t+J+1)\le 2^{-J+1}d_{t+J}\to 0$ yields
\[
  D(t+1) = \sum_{j=0}^\infty 2^{-j-1} C_{t+j}.
\]
If $D(t+1)/d_t\to\alpha$, the identity for $D(t+2)$ gives $C_t/d_t\to(2-\sqrt2)\alpha$, since $d_{t+1}/d_t\to\sqrt2$. Conversely, suppose $C_t/d_t\to(2-\sqrt2)\alpha$. Theorem~\ref{thm:exact} gives $d_{t+j}/d_t\le C2^{j/2}$ uniformly in $t\ge1,j\ge0$, and $d_{t+j}/d_t\to2^{j/2}$ for each fixed $j$. Since $C_t\le2d_t$, dominated convergence in the series gives
\[
 \lim_{t\to\infty}\frac{D(t+1)}{d_t}
 =(2-\sqrt2)\alpha\sum_{j\ge0}2^{-j-1}2^{j/2}=\alpha.
\]

\begin{remark}[Open problem on $D(k)$ and continuum obstruction]\label{rem:a064660_open}
At $t=38$, exact computation gives $d_{38}=209{,}555$, $D(39)=379{,}726$, $A_{38}=13{,}730$, $B_{38}=25{,}654$, $e_{38}=0$, and $C_{38}=225{,}213$, with $D(39)/d_{38}\approx 1.8121$. Theorem~\ref{thm:jump_count} below leaves open an exponential lower bound, the stronger bound $D(k)=\Omega(L(k))$, and convergence of $D(k)/L(k)$ to the value near $1.80$ suggested by Taylor's data~\cite{Taylor2014}. Note that the continuum limit Theorem~\ref{thm:exact} alone cannot resolve this: refining every unit box of a partition into an $m\times m$ grid leaves its normalized polar-log density $f_t$ unchanged while multiplying $d$ by $m$ and leaving $D$ fixed.
\end{remark}

\subsubsection*{Counting jumps on polynomial scales}
The proof of the quadratic bound used the first interval of consecutive jumps. To reach higher powers we count jumps in separate intervals, without requiring consecutive positions. Put $\mathcal H_n=\sum_{i=1}^n 1/i$.

\begin{theorem}[Super-polynomial lower bound]\label{thm:jump_count}
For every fixed integer $j\ge1$ and every $L>0$ there are $U>L$ and $c>0$ such that for all sufficiently large integers $T$,
\begin{equation}\label{eq:jump_count}
 \bigl|S_T\cap[LT^j,UT^j]\bigr|\ge cT^{j+1-\mathcal H_{j+1}} .
\end{equation}
In particular, $D(k)/k^m\to\infty$ for every fixed real $m>0$.
\end{theorem}

Write $N_t(q)=\#\{i\ge1:M_t(i)\ge q\}$, so $N_t=M_t^*$ and $M_{t+1}=M_t+N_t$ pointwise. Extend both sequences by zeros. For $M_t(q)>0$ define the displacement $J_t(q)=M_t(M_t(q))$. At a jump $p\in S_t$ one has $N_t(M_t(p))=p$, whence
\begin{equation}\label{eq:jump_map}
 \Phi_t(p):=p+J_t(p)=M_{t+1}(M_t(p))\in V_{t+1}\subseteq S_{t+2}.
\end{equation}
Since $M_t$ is nonincreasing, $J_t$ is nondecreasing and $\Phi_t$ is strictly increasing. The restriction to jumps matters. For example, $M_4=(8,4,2,1,1)$ has five positive entries but only four jumps.

\subsubsection*{Fibonacci levels}
Use $\Fib_0=0$. The endpoint identities above give
\[
 M_t(1)=\Fib_{t+2},\quad M_t(2)=\Fib_{t+1}-1,\quad
 N_t(1)=\Fib_{t+1},\quad N_t(2)=\Fib_t .
\]
For $0\le j\le t$ put $A_j(t)=\Fib_{t+1-j}$. In the rest of this subsection the level counts and deficits are
\[
 K_j(t)=N_t(A_j(t)+1),\qquad H_j(t)=M_t(A_j(t)+1),\qquad
 \Delta_j(t,q)=A_j(t)-M_t(q).
\]
Thus $H_j(t)$ here counts entries of $N_t$ strictly above $A_j(t)$. Use $\bar K_j,\bar H_j$ for the corresponding counts at or above $A_j(t)$. Also put $A_{-1}(t)=\Fib_{t+2}$ and define $\Delta_{-1}$ by the same difference. Then $\Delta_{-1}(t,1)=0$ and $\Delta_{-1}(t,2)=\Fib_t+1$.

\begin{lemma}[Fibonacci levels]\label{lem:fib_levels}
For each fixed $j\ge0$, $K_j(t)$ and $H_j(t)$ are nondecreasing in $t\ge j$. We have $H_0=0$, $K_0(0)=0$ and $K_0(t)=1$ for $t\ge1$. For $j\ge1$,
\begin{equation}\label{eq:level_steps}
 \begin{aligned}
 H_j(t)&=H_{j-1}(t-1)+K_{j-1}(t-1),\\
 K_j(t)&\le K_j(t+1)\le K_j(t)+H_j(t).
 \end{aligned}
\end{equation}
Moreover $\bar K_j(t)=O_j(t^j)$ for $j\ge0$ and $\bar H_j(t)=O_j(t^{j-1})$ for $j\ge1$.
\end{lemma}

\begin{proof}
The endpoints give the claims at level zero. For $j\ge1$, $A_j(t)=A_{j-1}(t-1)$. Substituting in the recurrence proves the first identity of~\eqref{eq:level_steps} and, by induction on $j$, monotonicity of $H_j$. To begin the induction in $t$ for $K_j$, observe that $K_j(j)=\Fib_j$, $K_j(j+1)=\Fib_{j+1}$, and their difference $\Fib_{j-1}$ is at most $H_j(j)=\Fib_{j+1}-1$.

For $t\ge j+1$, the lengths of the prefixes on which $M_t>A_j(t)$ and $N_t>A_j(t-1)$ are, respectively,
\[
 K_j(t),\qquad M_t(A_j(t-1)+1)=H_j(t-1)+K_j(t-1).
\]
The sum of the two thresholds is $A_j(t+1)$. Where both inequalities hold, their sum holds strictly, and beyond both prefixes the sum cannot exceed the threshold. Thus $K_j(t+1)$ is between the two prefix lengths. The preceding induction step bounds the first by the second, and monotonicity up to time $t$ bounds the second by $K_j(t)+H_j(t)$. This proves~\eqref{eq:level_steps}.

For weak inequalities, $\bar K_0=1$ and $\bar H_0\le2$. The first identity holds with bars, and the same prefix argument gives
\[
 \bar K_j(t+1)\le\max\{\bar K_j(t),\bar H_j(t-1)+\bar K_j(t-1)\}.
\]
Induction on $j$ first gives $\bar H_j(t)=O_j(t^{j-1})$. The running maximum of $\bar K_j$ can then increase by at most $O_j(t^{j-1})$ per step. Summation proves the other bound.
\end{proof}

\begin{lemma}[Upper bound for the deficit]\label{lem:deficit_upper}
For integers $t\ge j\ge0$, $r\ge0$ and $1\le q\le\binom r{j+1}$,
\begin{equation}\label{eq:deficit_upper}
 \Delta_j(t,q)\le E(t,r):=\sum_{i=0}^r\binom ti .
\end{equation}
Here and below an out-of-range binomial coefficient is zero.
\end{lemma}

\begin{proof}
Induct on $t$ for all levels at once. If $t\le j+1$, then $A_j(t)=1$. For $t\le2$ the bound follows as well since $r\ge j+1$. Otherwise set $p=\binom{r-1}j\ge1$ and $Y=A_j(t-2)-E(t-2,r-1)$. If $q>p$, then $q-p\le\binom{r-1}{j+1}$, so $M_{t-2}(q-p)\ge Y$. Also
\[
 M_{t-3}(p)\ge A_j(t-2)-E(t-3,r-1)\ge Y.
\]
This uses level $j-1$ and $A_{j-1}(t-3)=A_j(t-2)$, or $p=1$ and $\Delta_{-1}(t-3,1)=0$ if $j=0$. Thus for each positive integer $i\le Y$,
\[
 M_{t-2}(i)\ge N_{t-3}(i)\ge p,\qquad N_{t-2}(i)\ge q-p ,
\]
the last bound being automatic when $q\le p$. Consequently $M_{t-1}(i)\ge q$ and $N_{t-1}(q)\ge Y$, also true for $Y\le0$. Adding the induction bound for $M_{t-1}(q)$ gives
\[
 \Delta_j(t,q)\le E(t-1,r)+E(t-2,r-1)\le E(t,r)
\]
by Pascal's identity.
\end{proof}

For fixed $j\ge1$, choose a small constant $\xi>0$ and set $r=\lfloor\xi t\rfloor$. The estimate $E(t,r)\le(r+1)(et/r)^r$ gives $E(t,r)=o(\Fib_{t-j})$ if $\xi\log(e/\xi)<\log\varphi$. Since $A_{j-1}(t)-A_j(t)=\Fib_{t-j}$, applying~\eqref{eq:deficit_upper} at level $j-1$ and using Lemma~\ref{lem:fib_levels} proves
\begin{equation}\label{eq:level_size}
 \binom rj\le K_j(t),\qquad K_j(t)=\Theta_j(t^j).
\end{equation}
At level zero, taking $r=p$ fixed in~\eqref{eq:deficit_upper} gives only a polynomial loss. Thus for each fixed $p\ge2$, eventually $\Fib_t<M_t(p)<\Fib_{t+1}$ and $J_t(p)=1$. Since $1\in S_0$, $2\in S_2$ and the sets are nested,~\eqref{eq:jump_map} puts every fixed positive integer in $S_t$ for all sufficiently large $t$.

\begin{lemma}[Lower bound for the deficit]\label{lem:deficit_lower}
For each $j\ge0$ there are $C_j>0$ and $0<c_j<1/20$ such that for all sufficiently large integers $s$, with $m=\lfloor c_js\rfloor$ and integers $0\le r\le m$,
\begin{equation}\label{eq:deficit_lower}
 q\ge C_j(s^j+r^{j+1})\quad\Longrightarrow\quad
 \Delta_j(s,q)\ge\binom mr .
\end{equation}
\end{lemma}

\begin{proof}
Induct on $j$ with $c_0=1/40$ and $c_j=c_{j-1}/4$ for $j\ge1$. We use times $s-2m\le u\le s$. At level zero take $P=2$. For $j\ge1$ take
\[
 P=\left\lceil C_{j-1}(s^{j-1}+r^j)\right\rceil+
       \max_{s-2m\le u\le s} H_j(u-3)+2 .
\]
Here $P=O_j(s^{j-1}+r^j)$ for $j\ge1$ by Lemma~\ref{lem:fib_levels}. Throughout the time interval,
\begin{equation}\label{eq:previous_deficit}
 \Delta_{j-1}\bigl(u-3,P-H_j(u-3)\bigr)\ge\binom mr .
\end{equation}
Indeed, for $j\ge1$ the input meets the preceding level's threshold and $\lfloor c_{j-1}(u-3)\rfloor\ge m$ for large $s$. For $j=0$ use $\Delta_{-1}(u-3,2)=\Fib_{u-3}+1$. In both cases $2^m<\Fib_{u-3-j}$ for large $s$, since $c_j\le1/40$ and $j$ is fixed.

Suppose $x>P$, $1\le\ell\le\binom mr$ and $\Delta_j(u-2,x-P)\ge\ell$. Set $i=A_j(u-2)-\ell+1$. Then $i>A_j(u-3)$ because the gap of the two levels is $\Fib_{u-3-j}$. The deficit hypothesis gives $M_{u-2}(x-P)<i$, hence $N_{u-2}(i)<x-P$. Also~\eqref{eq:previous_deficit} and $A_{j-1}(u-3)=A_j(u-2)$ imply $M_{u-3}(P-H_j(u-3))<i$. It follows that
\[
 M_{u-2}(i)=M_{u-3}(i)+N_{u-3}(i)
 \le H_j(u-3)+N_{u-3}(i)<P.
\]
Adding gives $M_{u-1}(i)<x$, so $N_{u-1}(x)\le i-1=A_j(u-2)-\ell$. The Fibonacci recurrence now gives the local implication
\begin{equation}\label{eq:deficit_step}
 \Delta_j(u-2,x-P)\ge\ell
 \quad\Longrightarrow\quad
 \Delta_j(u,x)\ge\Delta_j(u-1,x)+\ell .
\end{equation}

Choose $C_j$ large enough that the hypothesis in~\eqref{eq:deficit_lower} ensures
\[
 q-rP>\max_{s-2m\le u\le s}\bar K_j(u)+2.
\]
This is possible by Lemma~\ref{lem:fib_levels}, since $rP=O_j(s^j+r^{j+1})$ for $j\ge1$ and $rP=2r$ for $j=0$. Thus every deficit used below is at least one.

Consider paths of $m$ steps with $r$ steps of type two. Type one subtracts $(1,0)$ from the time and position, and type two subtracts $(2,P)$. After $h$ steps, $b$ of type two, the node is $(u,x)=(s-h-b,q-bP)$. For $0\le r-b\le m-h$ we claim that its deficit is at least $\binom{m-h}{r-b}$. If all remaining steps have one type, the bound is one. Otherwise induct backwards and take $\ell=\binom{m-h-1}{r-b-1}$. This counts completions after a specified prefix ending in a type two step and is at most $\binom mr$. The second child has deficit at least $\ell$, and $x>P$ since $b<r$. Apply~\eqref{eq:deficit_step} and add the bound $\binom{m-h-1}{r-b}$ for the first child. Pascal's identity proves the claim, and its value at the root is~\eqref{eq:deficit_lower}.
\end{proof}

\subsubsection*{Displacement of a jump}
Fix $j\ge1$ and put $\sigma=j/(j+1)$ and $\beta=j\sigma=j-1+1/(j+1)$. In particular $\sigma+\beta=j$. The next estimates are uniform in integer times $T/2\le t\le T$. Logarithms without a base in these estimates are natural.

\begin{lemma}[Displacement]\label{lem:jump_shift}
There exist $R,c,C>0$ depending only on $j$ such that for each fixed $P\ge1$ and all sufficiently large $T$,
\begin{equation}\label{eq:displacement}
 K_j(t)+RT^{j-1}\le q\le PT^j
 \quad\Longrightarrow\quad
 cT^\beta\le J_t(q)\le CP^\sigma T^\beta .
\end{equation}
The starting value of $T$ may depend on $P$.
\end{lemma}

\begin{proof}
We first show that in this range, for some $c',C'>0$ independent of $P$,
\begin{equation}\label{eq:log_deficit}
 c'T^\sigma\log T\le\log\Delta_j(t,q)
 \le C'P^{1/(j+1)}T^\sigma\log T .
\end{equation}
For the upper bound take $r=\lceil B_1P^{1/(j+1)}T^\sigma\rceil$ in~\eqref{eq:deficit_upper}, with $B_1$ large enough that $\binom r{j+1}\ge PT^j$. Use $E(t,r)\le(t+1)^{r+1}$.

For the lower bound,~\eqref{eq:level_size} gives $K_j(t)\ge\kappa T^j$ with $\kappa>0$. Choose $0<\alpha<1/4$ and $\nu>0$ so small that $C_j(\alpha^j+\nu^{j+1})<\kappa$. Set $s=\lfloor\alpha T\rfloor$, $r=\lfloor\nu T^\sigma\rfloor$ and $m=\lfloor c_js\rfloor$. Then $r\le m$ for large $T$, and Lemma~\ref{lem:deficit_lower} applies at time $s$ to the same $q$. Hence
\[
 \log\Delta_j(s,q)\ge\log\binom mr\ge r\log(m/r)\ge c'T^\sigma\log T
\]
because $\sigma<1$. Keep $q$ fixed as time increases. For $s<u\le t$, Lemma~\ref{lem:fib_levels} gives
\[
 M_{u-1}(A_j(u-2)+1)=H_j(u-2)+K_j(u-2)
 \le C_1^*T^{j-1}+K_j(t)<q
\]
for a constant $C_1^*$ depending only on $j$, once $R>C_1^*$. Thus $N_{u-1}(q)\le A_j(u-2)$ and $\Delta_j(u,q)\ge\Delta_j(u-1,q)$. This proves~\eqref{eq:log_deficit}. Its upper bound is $o(T)$ for fixed $P$, so $\Delta_j(t,q)<\Fib_{t-1-j}$ for large $T$, that is, $M_t(q)>A_{j+1}(t)>0$.

We compare deficits at the common height $A_{j-1}(t-1)=A_j(t)$. For a small fixed $\eta>0$ put $p_-=\lfloor\eta T^\beta\rfloor$ and take $r=\lceil B_2\eta^{1/j}T^\sigma\rceil$, choosing $B_2$ so that $\binom rj\ge p_-$. Lemma~\ref{lem:deficit_upper} bounds $\Delta_{j-1}(t-1,p_-)$ by $E(t-1,r)$. Since $\log E(t-1,r)\le(r+1)\log t$, choosing $\eta$ small after $B_2$ makes this logarithm less than the lower bound in~\eqref{eq:log_deficit}. Therefore $M_{t-1}(p_-)>M_t(q)$, and
\[
 J_t(q)\ge N_{t-1}(M_t(q))\ge p_-.
\]

Conversely, put $r=\lceil B_3P^{1/(j+1)}T^\sigma\rceil$ and
\[
 p_+=\left\lceil C_{j-1}\bigl((t-1)^{j-1}+r^j\bigr)\right\rceil,\qquad
 m'=\lfloor c_{j-1}(t-1)\rfloor .
\]
For each fixed $P$ and large $T$, $\log(m'/r)\ge(1-\sigma)(\log T)/2$. Taking $B_3>2C'/(1-\sigma)$, we obtain from~\eqref{eq:deficit_lower} at level $j-1$ that
\[
 \Delta_{j-1}(t-1,p_+)\ge\binom{m'}r
 \ge(m'/r)^r>\Delta_j(t,q).
\]
Hence $N_{t-1}(M_t(q))<p_+$. Since $M_t(q)>A_{j+1}(t)=A_j(t-1)$, we also have $M_{t-1}(M_t(q))\le H_j(t-1)$. Adding gives $J_t(q)\le p_++H_j(t-1)\le CP^\sigma T^\beta$, using $\beta>j-1$ and $P\ge1$. This proves~\eqref{eq:displacement}.
\end{proof}

\subsubsection*{Injections at successive times}
\begin{proof}[Proof of Theorem~\ref{thm:jump_count}]
We prove~\eqref{eq:jump_count} by induction on $j$, starting with the same assertion at $j=0$. Its exponent is zero, and any fixed integer $p>L$ eventually belongs to $S_T$ by~\eqref{eq:jump_map} and the argument after~\eqref{eq:level_size}.

Fix $j\ge1$ and use the constants in Lemma~\ref{lem:jump_shift}. We claim that there is $B_0>R$ such that, uniformly for integers $3T/4\le s\le T$, the interval
\begin{equation}\label{eq:entry_band}
 I_s=[K_j(s)+RT^{j-1},\,K_j(s)+B_0T^{j-1}]
\end{equation}
contains at least $c_0T^{j-\mathcal H_j}$ elements of $S_s$ for a constant $c_0>0$.

Write $t=s-2$. For any sufficiently large fixed $L_0$, the induction hypothesis supplies at least a constant times $T^{j-\mathcal H_j}$ distinct $p\in S_{t-1}$ in $[L_0T^{j-1},U_0T^{j-1}]$ for a fixed $U_0$. Indeed, use left coefficient $2^{j-1}L_0$ there, since $T/2\le t-1\le T$ for large $T$. By~\eqref{eq:level_steps} and Lemma~\ref{lem:fib_levels} we can fix $L_0$ before $U_0$ so that
\[
 L_0T^{j-1}>K_{j-1}(t-1),\qquad
 (L_0-R)T^{j-1}>K_j(t+2)-K_j(t).
\]
Set $x=M_{t-1}(p)$. The first inequality gives $x\le A_{j-1}(t-1)=A_j(t)$. Using~\eqref{eq:deficit_upper} at level $j-1$ with $r=O(T^{(j-1)/j})$ large enough that $\binom rj\ge p$ gives
\[
 0\le A_j(t)-x\le\exp\bigl(o(T^\sigma\log T)\bigr),\qquad x>A_{j+1}(t).
\]
Here $(j-1)/j<\sigma$, and for $j=1$ one may take $r$ fixed.

Take $q_0=\lceil K_j(t)+RT^{j-1}\rceil$. By~\eqref{eq:level_size}, $q_0$ is within the range of~\eqref{eq:log_deficit} for some fixed upper coefficient. Its lower bound gives $M_t(q_0)<x$. Consequently
\[
 K_j(t)\le N_t(x)<q_0,\qquad M_{t-1}(x)\le H_j(t-1).
\]
As $p$ is a jump at time $t-1$, $N_{t-1}(x)=p$. Applying the recurrence twice gives
\[
 M_{t+1}(x)=p+M_{t-1}(x)+N_t(x)\in V_{t+1}\subseteq S_{t+2}.
\]
These integers increase strictly with $p$, because $x$ is nonincreasing in $p$ and the two terms after $p$ are nonincreasing in $x$. They lie above $K_j(t+2)+RT^{j-1}$ by the choice of $L_0$. The upper bounds on $p$, $M_{t-1}(x)$ and $N_t(x)$ put them below $K_j(t+2)+B_0T^{j-1}$ for some fixed $B_0$. This proves the claim about~\eqref{eq:entry_band}.

Now let $m=\lceil A T^\sigma\rceil$, where $A>0$ will be fixed below. At times $T-2m,T-2m+2,\ldots,T$ insert the jumps just constructed in $I_s$. Before each insertion after the first, send all previously collected jumps at time $s-2$ through $\Phi_{s-2}$ in~\eqref{eq:jump_map}. These times exceed $3T/4$ for large $T$. As long as the upper cutoff $PT^j$ in~\eqref{eq:displacement} holds, every image lies strictly above $I_s$. Indeed, its displacement is at least $cT^\beta$, whereas the interval width and the increase of $K_j$ over two steps are $O_j(T^{j-1})$ and $\beta>j-1$. This also preserves the lower cutoff for the next step. Strict increase of $\Phi_{s-2}$ prevents any two old jumps from coalescing.

To justify the upper cutoff, first bound every inserted point by $D_0T^j$ using~\eqref{eq:level_size}. Choose $A$ with $Ac/2>L$, then choose a fixed $P>\max\{1,L\}$ with
\[
 D_0+2AC P^\sigma<P .
\]
This is possible because $\sigma<1$ and $C$ is independent of $P$. Up to and including a first step crossing $PT^j$, the total displacement of any point would be at most $mCP^\sigma T^\beta\le 2AC P^\sigma T^j$, since $\sigma+\beta=j$. This contradicts the choice of $P$. Thus all applications of~\eqref{eq:displacement} are valid.

Each point inserted in the first half of the time interval takes at least $m/2$ steps and ends above $LT^j$. The distinct final positions in $[LT^j,PT^j]$ therefore number at least a positive constant times
\[
 T^\sigma T^{j-\mathcal H_j}=T^{j+1-\mathcal H_{j+1}}.
\]
This proves~\eqref{eq:jump_count} with $U=P$. Given a fixed real $m>0$, choose a fixed $j$ with $j+1-\mathcal H_{j+1}>m$. Since $D(k)=|S_{k-1}|$, taking $T=k-1$ proves the asserted limit and completes the proof of Theorem~\ref{thm:a064660}.
\end{proof}

The constants and the starting time in~\eqref{eq:jump_count} depend on the fixed level $j$. The argument does not permit $j$ to grow with $T$.

\subsection{The 34-bit threshold}

\begin{proof}[Proof of Proposition~\ref{prop:r34}]
Start with the integers $1,\ldots,4096$. For $k=12,\ldots,51$ append $2^k+r\,2^{k-12}$ for $r=1,\ldots,4096$ in that order. This gives $167{,}936$ strictly increasing grid points $g_0,\ldots,g_M$ ending at $2^{52}$. Set $L_0=U_0=(1,0,\ldots,0)$ on the grid.

Suppose $L_t\le M_t\le U_t$ on the grid. Before each update check $U_t(g_M)=0$ and $U_t(g_0)<g_M$. For $x=g_i$, take the last grid point $g_j$ with $L_t(g_j)\ge x$. Then $M_t^*(x)\ge g_j$. For the last $g_{j'}$ with $U_t(g_{j'})\ge x$, monotonicity of $M_t$ gives $M_t^*(x)\le g_{j'+1}-1$. Use zero for either bound if the corresponding index does not exist. Add these bounds to $L_t(x)$ and $U_t(x)$, respectively. Equation~\eqref{eq:Mt_rec} preserves the enclosure, and both updated vectors remain nonincreasing in $x$.

We perform the $72$ updates using integer arithmetic. For each $1\le r\le34$, the inequalities $U_{t-1}(2^r)<2^r\le L_t(2^r)$ determine $t=T(2^r)$. The excess $t-2r$ is one at $r=1$, two at $2\le r\le4$, and three at $5\le r\le33$. At the last such index,
\[
 U_{68}(2^{33})=4{,}273{,}073{,}131<2^{33}\le8{,}623{,}322{,}758=L_{69}(2^{33}).
\]
The first excess of four occurs at $r=34$, since
\[
  U_{71}(2^{34}) = 17{,}096{,}716{,}659 \;<\; 17{,}179{,}869{,}184 = 2^{34} \;\le\; 34{,}062{,}323{,}445 = L_{72}(2^{34}). \qedhere
\]
\end{proof}

\section{Related Work, Open Problems, and Disclosures}\label{sec:related}

\subsection{Related work}

For a uniformly sampled partition of $N$, scaling both axes by $N^{-1/2}$ gives the classical limit curve $e^{-\pi x/\sqrt6}+e^{-\pi y/\sqrt6}=1$ in the positive quadrant~\cite{Vershik1996}. Here the partitions are deterministic. Theorem~\ref{thm:exact} concerns the density $\sqrt t\,f_t(\sqrt t\,z)$ in polar-log coordinates.

For the linear iteration in Remark~\ref{rem:obstruction}, let $\widetilde W_t(X)=e^X\tilde\phi_t(e^X)$. Then
\[
 \widetilde W_{t+1}(X)
 =\tfrac12\bigl(\widetilde W_t(X+a)+\widetilde W_t(X-a)\bigr).
\]
This is the discrete heat equation in the log-abscissa variable. In the partition recurrence the second term instead involves the transpose, as in~\eqref{eq:Wt_rec}. The phase argument in Section~\ref{sec:exact_proof} explains why the oscillations of the linear iteration disappear.

In the noiseless single-unit model of Popovski, Fouladgar and Simeone~\cite{Popovski2013}, the holder can keep the unit or transfer it to the other party. With a fixed initial holder, $t$ such decisions correspond to the $t$ gaps between $t+1$ stones in Taylor's game~\cite{Taylor2014,Taylor2018}. Huang and Kim~\cite{HuangKim2021} characterize the capacity region of a more general token-passing channel under vanishing average error. Our quantity $L(t+1)$ is the largest common alphabet size at a fixed horizon with zero error for every message pair.

The switch is a two-state relay~\cite{Relay} observed after each chosen input. Proposition~\ref{prop:equiv} gives the recurrence for disjoint candidate sets. Proposition~\ref{prop:tri_rec} treats arbitrary interleavings, including a common ordered grid.

\subsection{Concluding remarks and open problems}

The local limit theorem determines the leading constant for $L(k)$ and, through the area law, the centering term for dense threshold searches. The following questions concern information that these asymptotics leave undetermined.
\begin{enumerate}[label=(\arabic*),leftmargin=2em]
  \item \emph{Distinct parts.} Theorem~\ref{thm:jump_count} proves growth faster than every fixed power. Does $D(k)\ge b^k$ hold eventually for some $b>1$? Is $D(k)=\Omega(L(k))$? Does $D(k)/L(k)$ converge? Taylor's data suggest a value near $1.80$~\cite{Taylor2014}. Theorem~\ref{thm:a064660} gives an equivalent question about the overlap $C_t$, and Remark~\ref{rem:a064660_open} explains the limitation of a continuum argument.
  \item \emph{Rates of convergence.} Does $\delta_t\sim1/(2t)$ hold? The entropy estimate in Theorem~\ref{thm:exact} alone does not settle this question. At what rate does $\|\phi_t-\phi_t^\top\|_1$ tend to zero? What is the next term in the expansion of $t^{1/4}2^{-t/2}d_t$?
  \item \emph{Sparse interleavings.} Theorem~\ref{thm:triangle} settles the area law for dense diagrams and, more generally, whenever both projection sizes are $O(\sqrt A)$ as the feasible area $A$ tends to infinity. The hook shows why a bounded ratio of the two projection sizes alone does not suffice for sparse diagrams. When the larger projection divided by $\sqrt A$ is unbounded, which features of the boundary determine the correction to $B(\sqrt A)$?
\end{enumerate}

\subsection{Code availability}\label{sec:disclosure}

The five scripts require only the standard library of Python~3.9 or later. The MIT License for the code is in \texttt{anc/LICENSE.txt}.

The script \texttt{anc/verify\_lapidary\_v4.py} computes the partitions through $t=38$, checks selected identities and inequalities, and verifies Proposition~\ref{prop:r34} by integer arithmetic. The script \texttt{anc/generate\_figures.py} writes TikZ sources and SVG previews to subdirectories of \texttt{anc/}. Figure~\ref{fig:constant_convergence} uses Taylor's tabulated values~\cite{Taylor2018}.

The independent computation in \texttt{anc/nomoto.py} uses part multiplicities to check the jump maps, overlaps and level counts. The script \texttt{anc/fronts.py} computes initial segments of both partitions through $t=500$ and checks finite instances of~\eqref{eq:deficit_step}. Run these two programs in a fresh working directory. The former writes \texttt{nomoto.csv} and \texttt{jumps.csv}, the latter \texttt{fronts.csv}. Finally, \texttt{anc/ferrers.py} compares~\eqref{eq:ferrers_dp} with direct voltage search in both initial states through six candidates per set. It also checks tied ranks and the boundary count in Lemma~\ref{lem:necessary_area}. These finite checks are independent of the asymptotic proofs.

\subsection*{Use of generative AI}
The author used OpenAI GPT and Codex, Google Gemini, DeepSeek, and xAI Grok for literature searches, exploration of proof strategies, counterexample searches, critical review of drafts, proposed revisions to proofs and prose, typesetting, and preparation of verification code. The author takes full responsibility for the arguments, references, figures, and code.

\end{document}